%% file: main.tex
\documentclass[11pt,letterpaper,reqno]{amsart}

\usepackage{amsfonts}
\usepackage{amsmath}
\usepackage{amsthm, amscd}
\usepackage{mathtools}
\usepackage{mathabx}
\usepackage{amssymb}
\usepackage{mathrsfs}
\usepackage{graphicx}
\usepackage{caption}
\usepackage{subcaption}
\usepackage{float}
\usepackage{xypic}
\usepackage[abs]{overpic}
\usepackage[alphabetic]{amsrefs}
\usepackage{etex}
\usepackage{tikz-cd}
\usepackage{xcolor}
\usepackage{enumitem}
\usepackage{hyperref}
\hypersetup{
	colorlinks,
	linkcolor=[rgb]{0,0,0.7},
	urlcolor=[rgb]{0,0,0.4},
	citecolor=[rgb]{0.4,0.1,0}
}

\allowdisplaybreaks

\theoremstyle{plain}\newtheorem{Theorem}{Theorem}[section]
\theoremstyle{plain}\newtheorem{Corollary}[Theorem]{Corollary}
\theoremstyle{plain}\newtheorem{Lemma}[Theorem]{Lemma}
\theoremstyle{plain}\newtheorem{Definition}[Theorem]{Definition}
\theoremstyle{plain}\newtheorem{Proposition}[Theorem]{Proposition}
\theoremstyle{plain}
\theoremstyle{plain}\newtheorem{Conjecture}[Theorem]{Conjecture}
\theoremstyle{plain}\newtheorem*{Claim*}{Claim}
\theoremstyle{plain}\newtheorem*{Theorem*}{Theorem}
\theoremstyle{plain}\newtheorem{Question}[Theorem]{Question}

\theoremstyle{remark}\newtheorem{Remark}[Theorem]{Remark}
\theoremstyle{remark}
\theoremstyle{remark}\newtheorem*{Exercise*}{Exercise}
\theoremstyle{remark}\newtheorem*{Notation*}{Notation}

\numberwithin{equation}{section}

\usepackage{lipsum}

\DeclareMathOperator{\Spinc}{\mathrm{Spin}^\mathbb{C}}

\newcommand{\Diff}{\mathrm{Diff}}

\newcommand{\Pin}{\mathrm{Pin}}
\newcommand{\spinc}{spin$^c$ }

\newcommand{\Aut}{\mathrm{Aut}}
\newcommand{\SW}{\mathrm{SW}}

\newcommand{\ind}{\mathrm{Ind}}

\def\det{\mathrm{det}}

\def\rank{\mathrm{rank}}

\def\End{\operatorname{End}}

\def\pr{\mathrm{pr}}
\def\Fr{\mathrm{Fr}}
\def\Spin{\mathrm{Spin}}
\def\Pin{\mathrm{Pin}}

\def\cH{\mathcal{H}}

\def\cK{\mathcal{K}}
\def\cL{\mathcal{L}}

\def\cN{\mathcal{N}}

\def\cS{\mathcal{S}}

\def\cU{\mathcal{U}}
\def\cV{\mathcal{V}}
\def\cW{\mathcal{W}}

\def\bP{\mathbb{P}}

\newcommand{\Z}{\mathbb{Z}}

\newcommand{\R}{\mathbb{R}}
\newcommand{\C}{\mathbb{C}}
\newcommand{\HH}{\mathbb{H}}
\newcommand{\CP}{\mathbb{CP}}
\newcommand{\RP}{\mathbb{RP}}
\newcommand{\HP}{\mathbb{HP}}

\newcommand{\F}{\mathbb{F}}
\newcommand{\fr}{\mathfrak}
\newcommand{\id}{\mathrm{id}}
\newcommand{\ii}{\mathrm{i}}
\newcommand{\dd}{\mathrm{d}}

\newcommand{\Th}{\mathrm{Th}}

\title{Obstructions to Homotopy Coherent Actions on $4$-Manifolds}
\author{Yujie Lin}
\address{Qiuzhen College, Tsinghua University, China}
\email{lyj23@mails.tsinghua.edu.cn}

\author{Yi Sha}
\address{School of Mathematical Sciences, Peking University, China}
\email{Sha\_Yi\_glgjssy@pku.edu.cn}
\begin{document}
\begin{abstract}
    A smooth homotopy coherent action of a topological group $G$ on a smooth manifold $X$ is a continuous map $BG\to B\Diff(X)$, which is a more flexible notion when a genuine action is too rigid. We study two types of problems about the existence of smooth homotopy coherent actions on $4$-manifolds: the extension problem and the realization problem. For the extension problem, we prove that no closed smooth spin $4$-manifold with nonzero signature admits a homotopy coherent $S^1$-action that is linear near a fixed point with an odd sum of weights. For the realization problem, we prove that Dehn twists in spin $4$-manifolds with nonzero signature and reflections in their blow-ups are not homotopy coherently realizable. These results are proved by using twisted equivariant cohomology to study the family Seiberg--Witten maps. For the spin case, we use the twisted family spin structure introduced by Lin--Majewski--Rzemieniecki \cite{lin2026non} to deduce a twisted $\Pin(2)$-equivariant cohomological constraint. For the non-spin case, we introduce the notion of a twisted family real \spinc  structure and deduce a twisted $S^1$-equivariant cohomological constraint.
\end{abstract}

\maketitle
\input{Introduction}
\input{TwistSpin}
\input{TwistSpinc}
\input{CircleAction}
\input{Nielsen}

\bibliographystyle{plain}
\bibliography{ref}
\end{document}

%% file: Introduction.tex
\section{Introduction}
\label{sec: intro}
Let $G$ be a topological group and $X$ be a smooth manifold. A continuous map $f: BG\to B\Diff(X)$ is called a (smooth) homotopy coherent action on $X$. This notion arises naturally in situations where genuine group actions are too rigid and algebraic identities are replaced by coherent systems of homotopies. Homotopy coherent actions have recently found a number of applications in topology and received considerable attention; for example, see \cites{HLS-HF,BSU2,KPTcoherent,lin2026homotopy}. In this work, we consider two types of problems about the existence of certain homotopy coherent actions on a smooth connected spin $4$-manifold $X$: the extension problem and the realization problem. 

\subsection{Homotopy coherent extension problem and spin families}
Given a smooth manifold $W$ with boundary $Y$ and a topological group $G$ acting on $Y$, one may ask whether the $G$-action on the boundary admits a homotopy coherent extension over $W$. To be precise, is there a lift in the following diagram? 
\begin{center}
    \begin{tikzcd}
                                & B\mathrm{Diff}(W) \arrow[d] \\
BG \arrow[r] \arrow[ru, dashed] & B\mathrm{Diff}(Y)          
\end{tikzcd}
\end{center}
Here the bottom map is induced by the $G$-action on $Y$, and the vertical map is induced by restriction to the boundary.  Our first main result is the following theorem.
\begin{Theorem}\label{thm: circle action}
    Let $X$ be a closed connected smooth spin 4-manifold with $\sigma(X)\neq 0$. Denote $X^\circ=X-D^4$.  Let $(m,n)\in \mathbb{Z}^2$ with $m+n$ odd. Then the $S^1$-action on $\partial X^\circ\cong S^3\subset \mathbb{C}^2$ given by $(z,w)\mapsto(e^{\mathrm{i} m\theta}z, e^{\mathrm{i} n\theta}w)$ can not be homotopy coherently extended over $X^\circ$.
\end{Theorem}

As we will see in Section \ref{sec: circle}, if such an extension exists, by fiberwise capping with $D^4$, we obtain an $X$-bundle over $\mathbb{CP}^N$ for any $ N\geq 1$, whose vertical tangent bundle is not spin because $m+n$ is odd.  Thus, Theorem \ref{thm: circle action} is implied by the following result.
\begin{Theorem}\label{thm: spin over CP infty}
    Let $X$ be a closed connected smooth spin 4-manifold with $\sigma(X)\neq 0$. Then the vertical tangent bundle of any smooth $X$-bundle over $\mathbb{CP}^N$  is spin for all $N \geq {\lfloor(b^+(X)-1)/2\rfloor}$.
\end{Theorem}

If in addition $X$ is simply connected, then the boundary Dehn twist of $X^\circ$ is not smoothly isotopic to the identity if and only if any smooth $X$-bundle over $\mathbb{CP}^1\cong S^1$ is spin (see \cite{kronheimer2020dehn}*{Section 2}).  Therefore, applying Theorem \ref{thm: spin over CP infty} to this case and combining it with the topological triviality proved in \cite{OP25}, we can reprove the following results in \cite{baraglia2022bauer,kronheimer2020dehn,lin2023isotopy}.
\begin{Corollary}
    Let $X$ be a simply connected closed spin $4$-manifold with $\sigma(X) \neq 0$, $b^+(X) \leq 4$. Then the boundary Dehn twist on $X^{\circ}$ is exotic.
    In particular, the boundary Dehn twists on punctured $K3$ and $K3\#(S^2\times S^2)$ are exotic.
\end{Corollary}

\begin{Remark}{\ }
    \begin{enumerate}
        \item It's natural to ask whether Theorem \ref{thm: circle action} remains true when $m+n$ is even. In this case, the vertical tangent bundle of the $X$-bundle obtained by fiberwise capping is always spin, so Theorem \ref{thm: spin over CP infty} provides no obstruction. 
        \item One may also consider the extension problem for the subaction of $\mathbb{Z}/p\subset S^1$ on $\partial X^\circ$. 
        Kang--Park--Taniguchi proved that certain $\Z/p$-subactions of the Seifert $S^1$-actions on some Brieskorn spheres can not be homotopy coherently extended to certain $4$-manifolds that bound them \cite{KPTcoherent}.
        For $p=2$, however, such an extension may exist: the double branched cover of $\mathbb{CP}^2$ along a sextic curve is a $K3$ surface. % Hence extra assumptions are needed.
    \end{enumerate}
\end{Remark}

In 1970, Atiyah--Hirzebruch \cite{atiyah1970spin} proved that a closed connected spin manifold admitting a nontrivial smooth circle action has vanishing $\widehat A$-genus. In dimension four, the identity $\widehat A(X)=-\sigma(X)/8$ therefore rules out nontrivial smooth circle actions on spin 4-manifolds with nonzero signature. Then it is natural to ask whether an analogous statement holds for homotopy coherent actions of the topological group $S^1$.
\begin{Question}
    Is there a closed spin 4-manifold $X$ with $\sigma(X)\neq 0$ admitting a map $BS^1\to B\Diff(X)$ which is not null-homotopic? 
\end{Question}
The answer is affirmative: there exist such actions \cite{LinSha2026NonKinetic}. These examples are called phantom maps since they become null-homotopic once restricted to any finite-dimensional skeleton. In particular, they are null-homologous. This motivates the following conjecture:
\begin{Conjecture}
    Let $X$ be a closed spin 4-manifold with $\sigma(X)\neq 0$. All continuous maps $BS^1\to B\Diff(X)$ induce trivial homomorphisms of reduced (co)homology groups.
\end{Conjecture}
Theorem \ref{thm: spin over CP infty} provides some evidence for this conjecture. More generally, we prove the following result.

\begin{Theorem}\label{Thm: nilpotency}
    Let $X$ be a closed connected smooth spin 4-manifold with $\sigma(X)\neq 0$,  $B$ be a closed simply-connected smooth manifold such that $H^3(B;\mathbb{Z})$ has no $2$-torsion, and $\pi:E\to B$ be any smooth $X$-bundle. Then there exists $a\in H^2(B;\mathbb{Z})$ such that $w_2(T^vE)=\pi^*\bar{a}$ and $\bar{a}^{\lfloor(b^+(X)-1)/2\rfloor}=0$. Here $T^vE$ denotes the vertical tangent bundle and $\bar{a}\in H^2(B;\mathbb{Z}/2)$ is the mod $2$ reduction of $a$.
\end{Theorem}

Theorem \ref{Thm: nilpotency} is also of independent interest for the following reason. Baraglia--Konno \cite{baraglia2022bauer} and Kronheimer--Mrowka \cite{kronheimer2020dehn} proved that any smooth $E(2)$-bundle over $S^2$ is spin.  Lin--Majewski--Rzemieniecki \cite{lin2026non} proved that $w_2^n$ vanishes for the vertical tangent bundles of $E(2n)$-bundles $(n=1,2)$  over closed simply-connected 4-manifolds. Theorem \ref{Thm: nilpotency} gives an upper bound on the nilpotency index of $w_2(T^vE)$ for more general bundles.

\subsection{Homotopy coherent Nielsen realization problem}
Let $X$ be a smooth manifold, and $\iota\colon G\hookrightarrow \pi_0(\Diff(X))$ be a finite subgroup of the mapping class group. We say that $G$ is homotopy coherently Nielsen realizable if there exists a map
    $H\colon BG \to B\Diff(X)$
such that the following diagram commutes:
    \[
\begin{tikzcd}[column sep=large, row sep=large]
\pi_1(BG) \arrow[r, "{H_*}"{above, pos=0.5}] \arrow[d, equal]
& \pi_1(B\Diff(X)) \arrow[d, equal] \\
G \arrow[r, "\iota"{above, pos=0.5}]
& \pi_0(\Diff(X))
\end{tikzcd}
\]

In this work, we study the case of $G=\mathbb{Z}/2$ and $\mathrm{dim}_\mathbb{R}X=4$. Given any smoothly embedded sphere $S$ in $X$, if  $S\cdot S=\pm 2$, one can define a diffeomorphism called the Dehn twist near $S$ such that $\tau_S^2$ is smoothly isotopic to $\mathrm{id}$. If $S$ is a $(-1)$-sphere, one can define another diffeomorphism called a reflection along $S$ whose square is also smoothly isotopic to $\mathrm{id}$. For the precise definitions of these two kinds of diffeomorphisms, see for example \cite{lin2026homotopy}*{Sections 4 and 5}. \par
Suppose $X$ is a closed spin 4-manifold with $\sigma(X)\neq 0$. Konno \cite{konno2024dehn} proved that Dehn twists along smoothly embedded $(\pm 2)$-spheres in $X$ can not be smoothly isotopic to smooth involutions. This tells us that the classical Nielsen realization fails in this setting and generalizes the previous result of Farb--Looijenga for $K3$ surfaces \cite{farb2024nielsen}. When $X$ is of $K3$-type, the authors \cite{lin2026homotopy} proved that Dehn twists along $(-2)$-spheres are not homotopy coherently Nielsen realizable. Our next result is the homotopy coherent analogue of \cite[Theorem 1.1]{konno2024dehn} and generalizes \cite[Theorem~1.4~(1)]{lin2026homotopy}.

\begin{Theorem}\label{Thm: Dehn twist}
     Let $X$ be a closed smooth spin 4-manifold with $\sigma(X)\neq 0$. Let $S$ be a smoothly embedded sphere in $X$ with self-intersection $(\pm 2)$. Let $\tau_S$ be the Dehn twist along $S$. 
     Then the order-$2$ subgroup generated by $[\tau_S]$ in $\pi_0\Diff(X)$ is not homotopy coherently Nielsen realizable.
     
     To be precise, there is no smooth $X$-bundle $\pi: E\to \mathbb{RP}^N$ with $N\geq \max \{b^+(X)-1, 3\}$ and monodromy $[\tau_S]$.
\end{Theorem}

Suppose $X$ is a closed spin 4-manifold with $\sigma(X)< 0$. Konno--Miyazawa--Taniguchi proved that the reflection along the exceptional $(-1)$-sphere in $X\# \overline{\mathbb{CP}^2}$ is not Nielsen realizable \cite[Corollary 1.18]{konno2024involutions}. When $X$ is of $K3$-type, the authors proved that the simultaneous reflection is not homotopy coherently Nielsen realizable \cite[Theorem~1.4~(2)]{lin2026homotopy}. Our next result is a generalization of the above results. 

\begin{Theorem}\label{Thm: Reflection}
    Let $X$ be a closed smooth spin 4-manifold with $\sigma(X)< 0$. Let $r_S$ be the simultaneous reflection along all the $n$ exceptional $(-1)$-spheres in $X'=X\# n\overline{\mathbb{CP}^2}$. Then the order-$2$ subgroup generated by $[r_S]$ in $\pi_0\Diff(X')$ is not homotopy coherently Nielsen realizable. 
    
    To be precise, there is no smooth $X'$-bundle 
$\pi: E\to \mathbb{RP}^N$ with $N\geq \max \{b^+(X), 3\}$ and monodromy $[r_S]$. 
\end{Theorem}

\begin{Remark}{\ }
\begin{enumerate}
    \item Note that when $b^+(X)=3$, Theorem \ref{Thm: Dehn twist} and \ref{Thm: Reflection} also imply that the realization fails on the $3$-skeleton, recovering the results in \cite{lin2026homotopy}.
    \item Our previous work \cite{lin2026homotopy} uses numerical family Seiberg--Witten invariants and the computations there rely heavily on the conjugation symmetry of $K3$-type $4$-manifolds. So the previous method does not apply to the more general case considered here.
\end{enumerate}
\end{Remark}

\subsection{Main tools}
A homotopy coherent $G$-action on $X$ corresponds to an $X$-bundle over $BG$, and we want to use the family Seiberg--Witten theory to study this family. However, although we can equip $X$ with a spin or \spinc structure, the family may not admit a global spin or \spinc structure. To overcome this difficulty, we need to introduce a corresponding twisted structure on the family, which plays a central role in our arguments.

Theorem \ref{Thm: nilpotency} and \ref{Thm: Dehn twist} are both proved using twisted $\Pin(2)$-equivariant family Bauer--Furuta theory, which was first introduced by Lin--Majewski--Rzemieniecki in \cite{lin2026non}. In that paper, they used equivariant K-theory to study the twisted $\Pin (2)$-equivariant family monopole map, while here we use the $\cL$-twisted $\Pin (2)$-equivariant cohomology and obtain a constraint on equivariant Euler classes (Proposition \ref{prop:Euler class constraint}). This can be viewed as the twisted family analogue of Donaldson's diagonalization theorem.
When the fiber is $E(4)$, the equivariant K-theoretic method in \cite{lin2026non} yields a sharper bound on the nilpotency index of $w_2(T^vE)$ than in Theorem \ref{Thm: nilpotency}. 

To prove Theorem \ref{Thm: Reflection}, we extend the above approach to the non-spin case by introducing the notion of a twisted family real \spinc structure. We use the twisted $S^1$-equivariant cohomology to study the associated family monopole map, which gives us a similar constraint on equivariant Euler classes (Proposition \ref{prop:twist Euler class constraint}). This is also an analogue of Donaldson's diagonalization theorem. 

\subsection{Outline}
In section \ref{sec: twist spin}, we first review the construction of twisted $\mathrm{Pin}(2)$-equivariant family monopole maps via the twisted family spin structure introduced in \cite{lin2026non}, and then apply the twisted $\Pin (2)$-equivariant cohomology argument to derive a twisted family version of Donaldson's diagonalization theorem, see Proposition \ref{prop:Euler class constraint}. 
In section \ref{sec: twist spinc}, we generalize this framework further to the twisted family real \spinc structure to deal with the nonspin case and get a similar constraint (Proposition \ref{prop:twist Euler class constraint}). 
In section \ref{sec: circle}, we use Proposition \ref{prop:Euler class constraint} to prove Theorem \ref{Thm: nilpotency}, \ref{thm: spin over CP infty} and \ref{thm: circle action}. In subsection \ref{subsec: Dehn}, we use the same constraint to prove Theorem \ref{Thm: Dehn twist}. In subsection \ref{subsec: reflection}, we use the other constraint (Proposition \ref{prop:twist Euler class constraint}) to prove Theorem \ref{Thm: Reflection}. \\
\textbf{AI Declaration.} 
Generative AI tools were used to develop parts of the algebraic topology arguments, including Proposition \ref{prop:cohomology of BPin2_L}, Proposition \ref{Prop: spin vertical tangent bundle} and Proposition \ref{prop:existence of twisted family real spinc}. AI tools were also used to review the manuscript for potential mathematical errors and typographical mistakes. The manuscript is written by the authors, who take full responsibility for its content.\\
\textbf{Acknowledgements.} The authors are grateful to Jianfeng Lin for advising us to consider the twisted family spin structure in \cite{lin2026non} and for his encouragement throughout this work.
The authors would also like to thank Hokuto Konno and Xingpei Liu for helpful discussions.

%% file: TwistSpin.tex
\section{Twisted Family Spin Structure}
\label{sec: twist spin}
In \cite{lin2026non}, Lin--Majewski--Rzemieniecki defined the twisted family spin structure for $E(4)$-families and then gave a K-theoretic constraint.
We will discuss such twisted family spin structure in a more general way and consider a cohomology constraint.

\subsection{Twisted family spin structure}
Let $X$ be a connected closed oriented smooth $4$-manifold, and let $B$ be a closed smooth manifold with a basepoint $b_0 \in B$. 
Consider a smooth fiber bundle $X \to E \xrightarrow{p} B$. Identify $X$ with the fiber $E_{b_0}$ as a submanifold of $E$. 
This is called a family of $4$-manifolds over $B$, and we will denote it by $E/B$.

Define $T^vE \coloneqq \ker(TE \xrightarrow{p_*} TB)$ to be the \textbf{vertical tangent bundle} of the family.
\index{vertical tangent bundle}
We will always equip the vertical tangent bundle with a Riemannian metric $g_{E/B} = \{g_b\}_{b\in B}$.
Using this Riemannian metric, we will identify $T^vE$ with its dual bundle.

\begin{Definition} 
    \label{def:family spinc}
    A family \spinc or spin structure $\tilde{\fr{s}}$ is a lift of the orthonormal frame bundle $\Fr(E/B) \to E$ to a principal  $\Spinc(4)$- or $\mathrm{Spin}(4)$-bundle $P$.
    
    The standard $\Spinc(4)$ or $\mathrm{Spin}(4)$ action on $\C^2_+ \oplus \C^2_-$ gives an associated spinor bundle $S \to E$ which canonically decomposes into $S^+ \oplus S^-$ with canonical Hermitian metrics. 

    In particular, if a family \spinc structure can be induced from a family spin structure, then such a family \spinc structure is referred to as a \textbf{family spin \spinc structure}, or a \textbf{family self-conjugate \spinc  structure}.
\end{Definition}

\begin{Definition}
    \label{def:family Dirac}
    A \textbf{family \spinc connection} is a fiberwise unitary connection $A$ on $S$ that preserves the decomposition $S=S^+\oplus S^-$ and is compatible with the fiberwise Clifford multiplication.
    
    Given such a connection, one defines the family Dirac operator 
    $$D_A^+ \colon \Gamma^v(E/B;S^+) \to \Gamma^v(E/B;S^-),$$
    where $\Gamma^v(E/B;S^+)$ stands for the vertical section space (see Definition \ref{def:twisted H-bundle} for details).
\end{Definition}

The following lemma, which is a classical result in \cite[Chapter II, Appendix D]{SpinGeoLawson}, describes the obstruction to the existence of a family \spinc or spin structure.
\begin{Lemma}{\ }
    \label{lem:charateristic class of family spin}
    \begin{enumerate}
        \item There exists a family \spinc structure if and only if $W_3(T^vE)=0$. 
        \item There exists a family spin structure if and only if $w_2(T^vE)=0$.
    \end{enumerate}
    
Here $W_3(T^vE) = \tilde\beta(w_2(T^vE))$ is the integral Stiefel--Whitney class, where 
    $$\tilde\beta \colon H^2(E;\Z/2) \to H^3(E;\Z)$$
    is the Bockstein homomorphism with respect to $0 \to \Z \to \Z \to \Z/2 \to 0$. 
\end{Lemma}

Even if each fiber of $E \to B$ admits a spin structure, the vertical tangent bundle may not admit a family spin structure globally. 
The following definition describes the case in which the obstruction to a spin structure on $T^vE$ is pulled back from the base.
\begin{Definition}
    \label{def:twist family spin}
    Let $X$ be a spin $4$-manifold and $X\to E \xrightarrow{p} B$ be a smooth family. 
    \begin{enumerate}
        \item A class $a \in H^2(B;\Z)$ is called a \textbf{twisting class} if $p^*\bar a = w_2(T^vE)$.
        \item A Hermitian line bundle $\cL$ over $B$ is called a \textbf{twisting line bundle} if $c_1(\cL)$ is a twisting class.
        \item An \textbf{$\cL$-twisted family spin structure} on $E/B$ consists of a family \spinc structure $\tilde{\fr{s}}$, together with an isomorphism 
        \begin{equation}
            \lambda \colon \det(\tilde{\fr{s}}) \xrightarrow{\cong} p^*\cL. 
        \end{equation}
    \end{enumerate}
\end{Definition}

% Combining Lemma \ref{lem:obstruction of family spinc} and Lemma \ref{lem:lift of spin class}, we immediately have the following corollary:
% \begin{Corollary}
%     \label{cor:existence of twist spin}
%     If $X$ is spin, $H^1(X;\Z/2)=0$, $H^3(B;\Z)=0$, then there exists a twisting line bundle $\cL$ such that $E$ admits a $\cL$-twisted family spin structure.
% \end{Corollary}
% \begin{proof}
%     A \spinc structure on $T^vE$ with determinant line bundle $K$ is equivalent to a spin structure on $T^vE \oplus K_{\R}$. Such a structure exists precisely when $w_2(T^vE\oplus K_{\R})=0 $, which is equivalent to 
%     \begin{equation}
%         w_2(T^vE) \equiv c_1(K) \mod 2.
%     \end{equation}
%     Take $\cL$ such that $c_1(\cL) = a$, the corresponding family \spinc structure induces an $\cL$-twisted family spin structure.
% \end{proof}

The following correspondence is standard. See \cite{Gompf97}*{Proposition 1} for a proof.
\begin{Lemma}\label{lem:correspondence of twist spin}
    An $\cL$-twisted family spin structure on $E/B$ corresponds to a spin structure on $T^vE \oplus (p^*\cL)_{\R}$.
\end{Lemma}

The following lemma gives a sufficient condition for the existence of a twisted family spin structure.
\begin{Lemma}\label{lem:existence of twist spin}
    Suppose $X$ is spin, $H^3(B;\mathbb{Z})$ has no 2-torsion and the monodromy of $\pi: E\to B$ preserves the isomorphism class of a spin structure $\mathfrak{s}$ on $X$. Then there exists a twisting line bundle $\cL$ such that $E$ admits an $\cL$-twisted family spin structure.
\end{Lemma}
\begin{proof}
    Let $G=\Diff(X,\mathfrak{s})$ be the group of diffeomorphisms of $X$ that preserve the spin structure $\mathfrak{s}$, and let  $\hat{G}=\{(f,\varphi)\mid f\in G,\ \varphi: f^*\mathfrak{s}\cong \mathfrak{s}\}$. Then there is a short exact sequence:
    \[1\to \mathbb{Z}/2\to \hat{G}\to G\to 1.\]
It induces a fibration
\[K(\mathbb{Z}/2,1)\to B\hat{G}\to BG.\]
So the obstruction to lifting the structure group from $G$ to $\hat{G}$ is some class $\bar{a}\in H^2(B;\mathbb{Z}/2)$ and $w_2(T^vE)=\pi^* \bar{a}$. Since $H^3(B;\mathbb{Z})$ has no 2-torsion, the Bockstein homomorphism 
\[\beta: H^2(B;\mathbb{Z}/2)\to H^3(B;\mathbb{Z})\]
is zero. Hence there exists $a\in H^2(B;\mathbb{Z})$ whose mod $2$ reduction is $\bar{a}$. Pick a complex line bundle $\mathcal{L}\to B$ with $c_1(\mathcal{L})=a$. Then
\[W_3(T^vE)=\tilde{\beta}(w_2(T^vE))=\tilde\beta\pi^*(\bar{a})=\pi^*\beta(\bar{a})=0.\]
(Alternatively, use Lemma \ref{lem:correspondence of twist spin}.) So there exists a family \spinc-structure $\tilde{\mathfrak{s}}$ on $E$ with $\det(\tilde{\mathfrak{s}})\cong \pi^*\mathcal{L}$. In one word, from the viewpoint of transition functions, twisting by a suitable line bundle over the base cancels the obstruction to gluing the local family spin structures.
\end{proof}

From now on, we assume that an $\cL$-twisted family spin structure exists.

\begin{Lemma}
    \label{lem:induced fiberwise spin connection}
    A unitary connection $A$ on $\cL$ will induce a preferred family \spinc connection $\tilde A$ on $\tilde{\fr{s}}$, and the restriction of $\tilde A$ to each fiber is the corresponding spin connection.
\end{Lemma}
\begin{proof}
    The metric $g_{E/B}$ gives a fiberwise Riemannian connection $\nabla$ on $T^vE$, and $p^*A$ gives the determinant connection on $p^*\cL$. 
    Putting these together, we obtain a Riemannian connection on $T^vE \oplus (p^*\cL)_{\R}$. 
    By Lemma \ref{lem:correspondence of twist spin}, the family \spinc structure $\tilde{\fr{s}}$ corresponds to a spin structure $\fr{s}_{\cL}$ on $T^vE \oplus (p^*\cL)_{\R}$. 
    The Riemannian connection uniquely lifts to a spin connection on $\fr{s}_{\cL}$, and induces a \spinc connection $\tilde A$ on $\tilde{\fr{s}}$. 

    Since $p^*\cL$ is trivial on each fiber, the spin structure on $(T^vE \oplus (p^*\cL)_{\R})_b$ exactly corresponds to the spin structure on $(T^vE)_b$. Hence the restriction of $\tilde A$ to each fiber is the unique spin connection.
\end{proof}

Let $P_\cL$ be the frame bundle of $\cL \to B$, which is an $S^1$-principal bundle. 
Using the action $\theta \colon S^1 \to \Aut(\HH)$ given by $e^{\ii\theta}\cdot h \coloneqq e^{\ii\theta/2}he^{-\ii\theta/2}$, we can define the associated quaternion bundle $\HH_{\cL}\to B$.
The underlying complex vector bundle of $\HH_{\cL}$ is canonically isomorphic to $\underline{\C}_B \oplus \cL$.

Restricting the action to $\Pin(2) \subset \HH$, we similarly have the associated bundle of groups $\Pin(2)_{\cL} \to B$, equipped with fiberwise multiplication, inversion and unit:
\begin{gather*}
    \mu_{\cL}  \colon \Pin(2)_{\cL} \times_B \Pin(2)_{\cL} \to \Pin(2)_{\cL}, \\
    \iota_{\cL} \colon \Pin(2)_{\cL} \to \Pin(2)_{\cL}, \quad
    e_{\cL} \colon B \to \Pin(2)_{\cL}.
\end{gather*}
Notice that the action $\theta$ is trivial on $S^1 \subset \Pin(2)$, so the group bundle $\Pin(2)_{\cL}$ contains a canonical normal subgroup bundle $\underline{S^1}_B$.
Since $\Pin(2)/S^1 \cong C_2$, and the induced action on the quotient is trivial, we have a canonical isomorphism 
$\Pin(2)_{\cL}/\underline{S^1}_B \cong \underline{C_2}_B$.
The resulting quotient map defines 
\begin{equation}
    \label{eq:sign map}
    \epsilon \colon \Pin(2)_{\cL} \to \underline{C_2}_B.
\end{equation}
Although $\Pin(2)_{\cL}$ admits a canonical identity section, it does not admit a preferred global choice of the element $j$.

\begin{Definition}
    \label{def:group bundle action}
    Given a $G$-Lie group bundle $\pi\colon \tilde G \to B$ and a smooth fiber bundle $p:E\to B$,
    a \textbf{$\tilde G$-action on $E$} is a smooth map 
    \begin{align*}
        \rho \colon \tilde{G}\times_B E & \to E \\
        (g,x) & \mapsto g\cdot x
    \end{align*}
    satisfying:
    \begin{enumerate}
        \item $\rho$ preserves the fiber, i.e., $p(g\cdot x)=\pi(g) = p(x)$;
        \item The restriction to each fiber $E_b$ is a $\tilde G_b$ group action, i.e., $\forall b \in B, x\in E_b, g,h \in \tilde G_b$,
        \begin{equation}
            1_b \cdot x = x, \quad (gh)\cdot x = g\cdot(h\cdot x).
        \end{equation}
    \end{enumerate}
\end{Definition}

Given a $G$-Lie group bundle $\pi\colon \tilde G \to B$, we can use the standard bar construction to define the classifying space bundle $B\tilde G$ and the universal space bundle $E\tilde G$.

Viewing a topological group $G$ as a one-object topological category, we can define $BG$ as the geometric realization of its nerve.
Therefore, we can define the fiber of $B\tilde G$ at $b$ to be $|\cN_\bullet \tilde G_b|$, so we obtain a $BG$-fiber bundle $B\tilde G\to B$.

Similarly, we can use the simplicial method to define $EG$. Consider the simplicial space $\mathcal E_\bullet G $ given by $\mathcal{E}_n G \coloneqq G^{n+1}$ with face and degeneracy maps. Its geometric realization is a model for $ EG$.
So we can define the fiber of $E\tilde G$ at $b$ to be $|\mathcal{E}_\bullet \tilde G_b|$. 
There is a natural $\tilde G$-action on $E\tilde G$, and $E\tilde G/\tilde G = B\tilde G$.

By definition, it is easy to see that the classifying space bundle $B\Pin(2)_{\cL}$ is isomorphic to $P_{\cL} \times_{S^1} B\Pin(2)$, where the $S^1$-action on $B\Pin(2)$ is induced by $\theta$.

\begin{Definition}
    \label{def:fiberwise Borel construction}
    Let $\tilde G\to B$ be a group bundle, $F\to E\to B$ be a fiber bundle, and $\rho$ be a $\tilde G$-action on $E$. 
    The \textbf{Borel construction} $E\tilde G \times_{\tilde G} E$ is defined as 
    \begin{equation}
        E\tilde G \times_{\tilde G} E \coloneqq (E\tilde G \times_B E)/\tilde G,
    \end{equation}
    which is an $F$-bundle over $B\tilde G$. We also denote this construction as $E_{h\tilde G}$.

    The $\tilde G$-equivariant cohomology of $E$ is defined to be $H_{\tilde G}^*(E) \coloneqq H^*(E\tilde G\times_{\tilde G} E)$, which is an $H^*(B\tilde G)$-module for any coefficient ring.
\end{Definition}

\begin{Proposition}
    \label{prop:cohomology of BPin2_L}
    Under the notation above, we have $H^*(B\Pin(2)_{\cL};\F_2) = H^*(B;\F_2)[q,v]/(q^3+\bar a q)$, where $\deg q = 1,\deg v =4$, $\bar{a}=w_2(\cL)$.
\end{Proposition}
\begin{proof}
    Restricting the $S^1$-action $\theta$ on $\HH$ to $\mathrm{SU}(2)\subset \HH$, we obtain an associated $\mathrm{SU}(2)$-group bundle $p\colon \mathrm{SU}(2)_{\cL} \to B$.
    Taking the classifying space, we obtain $B\mathrm{SU}(2)_{\cL} $, which is an $\HP^{\infty}$-bundle over $B$. 
    We divide the calculations into four steps.

    \textbf{Step 1.} We first prove that
    \begin{equation}
        H^*(B\mathrm{SU}(2)_{\cL};\F_2) = H^*(B;\F_2)[v], \quad \deg v =4.
    \end{equation}
    
    The complex line bundle $\cL \to B$ can be pulled back from the universal line bundle $\xi \to BS^1 = K(\Z,2)$ via the map $f: B \to BS^1$. Hence 
    \begin{equation*}
        \xymatrix{
            B\mathrm{SU}(2)_{\cL} \ar[r]\ar[d] & B\mathrm{SU}(2)_{\xi} \ar[d] \\
            B \ar[r]^{f} & BS^1
        }
    \end{equation*}
    is a pullback diagram of $B\mathrm{SU}(2)$-fiber bundles.
    Since $BS^1$ is simply connected, the monodromy on $B\mathrm{SU}(2)_{\xi}$ is trivial.
    By the naturality of the pullback, the monodromy on $B\mathrm{SU}(2)_{\cL}$ is also trivial.
    Then the Leray--Serre spectral sequence associated with the fiber bundle $B\mathrm{SU}(2) \to B\mathrm{SU}(2)_{\cL} \to B$ has $E_2$-page $H^*(B;\F_2) \otimes H^*(B\mathrm{SU}(2);\F_2)$.
Note that this fiber bundle has a canonical section
\[s:B\to B\mathrm{SU}(2)_{\cL}\]
given by the basepoints in each fiber. So the pullback map
    \[p^*: H^*(B;\mathbb{F}_2)\to H^*(B\mathrm{SU}(2)_{\cL};\mathbb{F}_2)\]
is injective, which implies that every class in $H^*(B;\mathbb{F}_2)$ survives to the $E_\infty$ page. So $d_5(\hat{v})=0$, where $\hat v \in E_5^{0,4} \cong H^4(B\mathrm{SU}(2);\F_2)$ is the generator of $H^*(B\mathrm{SU}(2);\F_2)\cong \F_2[\hat{v}]$. Hence the Leibniz rule tells us 
    \begin{equation}
        d_r(a \hat v^k) =d_r(a)\hat v^k+a\,d_r(\hat v^k)=0,
    \end{equation}
for any $a \in E_2^{*,0} \cong H^*(B;\F_2)$. Therefore all differentials vanish, and $H^*(B\mathrm{SU}(2)_{\cL};\F_2) = H^*(B;\F_2)[v]$, where $v$ is the image of $\hat v$ surviving in the $E_\infty$-page.

    \textbf{Step 2.} We identify $B\Pin(2)_{\cL} \to B\mathrm{SU}(2)_{\cL}$ as the projectivization of a real vector bundle of rank $3$.
    
    $\mathrm{SU}(2)$ naturally acts on $\operatorname{Im}\HH$ via the standard double cover 
    \begin{align*}
        \mathrm{SU}(2) & \to \mathrm{SO}(\operatorname{Im}\HH) \cong \mathrm{SO}(3) \\
        g & \mapsto (x\mapsto gxg^{-1}).
    \end{align*}
    The induced action on $\bP(\operatorname{Im}\HH)$ is transitive and the stabilizer of $[\mathrm{i}]$ is $\Pin(2)$.
    Note that the $\theta$-action on $\HH$ preserves $\Pin(2)$ and $\mathrm{Im} \HH$, so it descends to actions on $\mathrm{SU}(2)/\Pin(2)$ and $\bP(\operatorname{Im}\HH)$. It's easy to check that $\mathrm{SU}(2)/\Pin(2) \cong \bP(\operatorname{Im}\HH) \cong \RP^2$ is a $\theta$-equivariant homeomorphism.
    Denote the associated vector bundle with respect to $\theta$ by $\operatorname{Im} \HH_{\cL}$ , then the preceding argument gives an $\mathrm{SU}(2)_{\cL}$-action on $\operatorname{Im} \HH_{\cL}$.
    The corresponding Borel construction 
    \begin{equation}
        \eta \coloneqq E\mathrm{SU}(2)_{\cL} \times_{\mathrm{SU}(2)_{\cL}} \operatorname{Im}\HH_{\cL}
    \end{equation}
    is a real vector bundle over $B\mathrm{SU}(2)_{\cL}$ of rank $3$.
    After taking projectivization, we have 
    \begin{align*}
        \bP(\eta) & =  E\mathrm{SU}(2)_{\cL} \times_{\mathrm{SU}(2)_{\cL}} \bP(\operatorname{Im}\HH_{\cL}) \\
        & \cong E\mathrm{SU}(2)_{\cL} \times_{\mathrm{SU}(2)_{\cL}} (\mathrm{SU}(2)_{\cL}/\Pin(2)_{\cL})  \\
        & \cong E\mathrm{SU}(2)_{\cL} / \Pin(2)_{\cL} \simeq B\Pin(2)_{\cL}.
    \end{align*}
    As a result, $B\Pin(2)_{\cL} \to B\mathrm{SU}(2)_{\cL}$ is the projectivization of $\eta$.

    \textbf{Step 3.} We compute the Stiefel--Whitney classes of $\eta$.

    Since $H^*(B\mathrm{SU}(2)_{\cL};\F_2) = H^*(B;\F_2)[v] $ with $\deg v =4$, the Stiefel--Whitney classes $w_1(\eta),w_2(\eta),w_3(\eta) \in H^{\leq 3}(B\mathrm{SU}(2)_{\cL};\F_2)$ must come from the base, i.e., there exists a unique $a_i \in H^i(B;\F_2)$ such that $p^*a_i = w_i(\eta)$, $i=1,2,3$. 

The basepoints of $B\mathrm{SU}(2)$ induce a canonical section $s\colon B \to B\mathrm{SU}(2)_{\cL}$. Then we have 
    \begin{equation}
        a_i = s^*p^*a_i = s^*w_i(\eta) = w_i(s^*\eta).
    \end{equation}
By definition, $s^*\eta = \operatorname{Im}\HH_{\cL} \cong \underline{\R}_B \oplus \cL_\mathbb{R}$, so we have $w(s^*\eta) = 1+\overline{a}$.

    \textbf{Step 4.} We determine the ring structure of $H^*(B\Pin(2)_{\cL};\F_2)$.

    Consider the Serre spectral sequence for $\RP^2 \xrightarrow{\iota} B\Pin(2)_{\cL} \xrightarrow{\pi} B\mathrm{SU}(2)_{\cL}$.
    Notice that $H^*(\RP^2;\F_2) = \F_2[\hat q]/(\hat q^3)$, so the monodromy action on it must be trivial.
    Therefore, the $E_2$-page is 
    \begin{equation}
        E_2^{*,*} = H^*(\RP^2;\F_2) \otimes H^*(B\mathrm{SU}(2)_{\cL};\F_2) = H^*(B;\F_2)[\hat q,v]/(\hat q^3).
    \end{equation}
    Let  $\xi_\eta \to \bP(\eta)$ be the tautological line bundle. Its pullback to $\RP^2$ via the inclusion $\iota$ is also the tautological bundle.
    Set $q \coloneqq w_1(\xi_\eta)$, then $\iota^*q = \hat q$, which implies that $\hat q$ survives to the $E_\infty$-page. 
    Similarly, $\iota^*(q^2) = \hat q^2$ implies that $\hat q ^2$ also survives to the $E_\infty$-page. So $E_2=E_\infty$ and
    as a graded $H^*(B\mathrm{SU}(2)_{\cL};\F_2)$-module, we have 
    \begin{equation}
        H^*(B\Pin(2)_{\cL};\F_2) = H^*(B\mathrm{SU}(2)_{\cL};\F_2)\langle 1,q,q^2\rangle.
    \end{equation}
    It remains to determine the coefficients in $q^3 = f_0+f_1q+f_2q^2$, where $f_i \in H^*(B\mathrm{SU}(2)_{\cL};\F_2)$.

    The inclusion $\xi_\eta \hookrightarrow \pi^*\eta$ defines a quotient bundle $\zeta \coloneqq \pi^*\eta/ \xi_\eta$ satisfying 
    \begin{equation}
        \label{eq:Whitney product}
        (1+w_1(\zeta)+w_2(\zeta))(1+q) =w(\zeta)w(\xi_\eta) = w(\pi^*\eta) = 1+\bar a.
    \end{equation}
    Comparing corresponding terms, we have 
    \begin{gather*}
        w_1(\zeta) = q, \quad w_2(\zeta) = \bar a + q^2.
    \end{gather*}
    Substituting these into \eqref{eq:Whitney product}, we get $q^3 + \bar a q = 0$, which implies that
    \begin{equation}
        H^*(B\Pin(2)_{\cL};\F_2) = H^*(B;\F_2)[q,v]/(q^3+\bar a q).
    \end{equation}
\end{proof}

Next we define the twisted quaternion structure on the twisted spinors.
\begin{Definition}
    \label{def:twisted H-bundle}
    Let $\cL \to B$ be a Hermitian line bundle as above and $f \colon M \to B$ be a smooth fiber bundle.
    A complex vector bundle $Q \to M$ is said to be an \textbf{$\cL$-twisted $\HH$-bundle} (also called $\HH_\cL$-bundles)
    if it admits a module bundle structure over $f^*\HH_{\cL}$, and the action of the canonical subbundle $\underline{\C}_M\subset f^*\HH_{\cL}$ agrees with the complex structure on $Q$.
    The \textbf{vertical section space} $\Gamma^v(M/B;Q)$ is a linear bundle over $B$, defined fiberwise by 
    \begin{equation}
        \Gamma^v(M/B;Q)_b \coloneqq \Gamma(M_b;Q|_{M_b}).
    \end{equation}
    
    In particular, when $Q$ is a Hermitian bundle, we will simply denote $L_k^2(M/B;Q)$ as the Sobolev completion of the corresponding vertical section space, which is a Hilbert bundle over $B$.
\end{Definition}

\begin{Lemma} \cite[Lemma 5.9]{lin2026non}
    \label{lem:quaternion structure on spinor bundle}
    Let $(\tilde{\fr{s}}, \lambda)$ be the $\cL$-twisted family spin structure supplied by Definition \ref{def:twist family spin}, and let
    $S^+ \oplus S^- \to E$ be its spinor bundle with respect to the family \spinc structure. 
    Then the following statements hold:
    \begin{enumerate}
        \item $S^\pm \to E$ are $\cL$-twisted $\HH$-bundles.
        \item $\forall k \geq 0$, $L_k^2(E/B;S^\pm)$ are $\HH_{\cL}$-modules.
        \item For a unitary connection $A$ on $\cL$, the induced family Dirac operator $D^+_{\tilde A} \colon L_{k+1}^2(E/B;S^+) \to L_k^2(E/B;S^-)$ is $\HH_{\cL}$-linear.
    \end{enumerate}
\end{Lemma}

We also introduce the following notion corresponding to the $\widetilde{\R}$ representation of $\mathrm{Pin}(2)$.
\begin{Definition}
    Let $\widetilde{\mathbb{R}}_\cL$ denote the trivial real line bundle over $B$ equipped with the $\mathrm{Pin}(2)_\cL$-action induced by the sign map $\epsilon$ in \eqref{eq:sign map}. A real vector bundle $U\to B$ is called an $\widetilde{\mathbb{R}}_\cL$-bundle if it's equipped with a $\mathrm{Pin}(2)_\cL$-action given fiberwise by $g\cdot u=\epsilon(g)u$.
\end{Definition}

\subsection{Finite-dimensional approximation of the family monopole map}

In this part, we will set up the family monopole map, the finite dimensional approximation, and the twisted $\Pin(2)$ symmetry on it. 
Fix an $\cL$-twisted family spin structure on $E/B$ and a unitary connection $A$ on $\cL$. 
We consider the Hilbert bundles for $k\geq 3$
\begin{gather*}
    \cU^+ \coloneqq L_{k+1}^2(E/B;S^+), \qquad \cU^- \coloneqq L_k^2(E/B;S^-), \\
    \cV^+ \coloneqq L_{k+1}^2\Omega_0^1(E/B;\ii \R), \quad \cV^- \coloneqq L_k^2\Omega^2_+(E/B;\ii \R) \oplus  L_k^2\Omega^0_0(E/B;\ii \R), \\
    \cW^+ \coloneqq \cU^+ \oplus \cV^+, \qquad \cW^- \coloneqq \cU^- \oplus \cV^-,
\end{gather*}
where $\Omega^p_0(E/B;\ii\R)$ consists of vertical $p$-forms that are fiberwise orthogonal to harmonic $p$-forms ($p=0,1$).

$\Pin(2)_{\cL}$ acts on $\cU^{\pm}$ via the $\HH_{\cL}$-structures in Lemma \ref{lem:quaternion structure on spinor bundle}, and acts on $\cV^{\pm}$ via the standard $C_2$-action inherited from \eqref{eq:sign map}, where $C_2$ acts on $\cV^{\pm}$ by multiplication by $\pm 1$.

\begin{Definition}
    \label{def:family monopole map}
    The family monopole map is 
    \begin{align*}
        \SW_B \colon \cU^+ \oplus \cV^+ = \cW^+ & \to \cW^- = \cU^- \oplus \cV^- \\
        (\phi,a) & \mapsto (D^+_{\tilde A + a} \phi, \dd^+ a - \rho^{-1}((\phi\phi^*)_0), \dd^*a),
    \end{align*}
    where $\rho \colon \ii \Lambda^2_+(T^vE) \to \ii\fr{su}(S^+)$ is the Clifford multiplication, and $(\phi\phi^*)_0$ stands for the traceless part of $\phi\phi^* \in \End(S^+)$. 
    Moreover, $\SW_B$ can be decomposed into $(l_U,l_V)+c$, where $l_U \coloneqq D^+_{\tilde A} \colon \cU^+ \to \cU^-$ and  $l_V \coloneqq \dd^+\oplus \dd^* \colon \cV^+ \to \cV^-$ are linear while $c(\phi,a)=(a\cdot\phi, -\rho^{-1}(\phi\phi^*)_0, 0)$ is quadratic. 
\end{Definition}

\begin{Lemma}
    \label{lem:equivariance of monopole map}
    The operators $l_U,l_V,c$ are all $\Pin(2)_{\cL}$-equivariant, and therefore $\SW_B$ is $\Pin(2)_{\cL}$-equivariant.
    Furthermore, $l_U$ is $\HH_{\cL}$-linear and Fredholm, $l_V$ is $\R$-linear and Fredholm, and the nonlinear part $c$ is compact.
\end{Lemma}

Then we set up the finite dimensional approximation by the same argument in \cite{baraglia2022bauer,lin2026non}. 
By Hodge theory, $l_V$ is fiberwise injective with cokernel $\operatorname{coker} l_V = \cH^+$, the bundle of fiberwise self-dual harmonic $2$-forms over $B$.
Choose a sufficiently large finite-dimensional trivial subbundle $V^+\subset \cV^+$, and set $V^- \coloneqq l_V(V^+)\oplus \cH^+ \subset \cV^-$. 
Next choose a sufficiently large finite-rank $\HH_{\cL}$-submodule bundle $U^- \subset \cU^-$, which is fiberwise transverse to $l_U(\cU^+) \subset \cU^-$, and define $U^+ \coloneqq l_U^{-1}(U^-)$.
The Fredholm properties imply that these vector bundles are of finite rank, and under appropriate choices they all admit $\Pin(2)_{\cL}$-actions: $U^{\pm}$ are $\HH_{\cL}$-bundles, while $V^\pm$ and $\mathcal{H}^+$ are $\widetilde{\R}_{\cL}$-bundles. Moreover, the orthogonal projections are all $\Pin(2)_{\cL}$-equivariant. 
We can therefore define the finite-dimensional approximation of the monopole map
\begin{equation}
    \label{eq:finite dimensional monopole map}
    \SW_B^{\text{fd}} \coloneqq (l_U,l_V)+\pr_{U^-\oplus V^-} \circ c \colon W^+ = U^+ \oplus V^+ \to U^- \oplus V^- = W^-.
\end{equation}

For sufficiently large approximations, the compactness of the Seiberg--Witten equations implies that there exist constants $R>0$ and $\varepsilon >0$, with $R$ sufficiently large, such that we have
\begin{equation}
    ||\SW_B^{\text{fd}} (\phi,a)|| >\varepsilon 
\end{equation}
uniformly over $B$ for all $||(\phi,a)||_{L_{k+1}^2}=R$.
Collapsing outside the $\varepsilon$-ball of $W^-$ therefore produces a pointed $\Pin(2)_{\cL}$-equivariant map over $B$
\begin{equation}
    \label{eq:monopole after compactification}
    \SW_{B,+}^{\text{fd}} \colon S_B^{W^+} \to S_B^{W_-},
\end{equation}
where $S_B^W$ stands for the fiberwise compactification. 
Collapsing the sections at infinity, we obtain a map of Thom spaces
\begin{equation}
    \SW_{B,+}^{\text{fd}} \colon \Th(W^+) \to \Th(W^-).
\end{equation}

The subbundle $\underline{S^1}_B\subset \Pin(2)_{\cL}$ acts on $U^\pm$ by scalar multiplication and acts on $V^\pm$ trivially. 
Therefore, on $S^1$-fixed points, $\SW_{B,+}^{\text{fd}}$ is $\Pin(2)_{\cL}$-equivariantly homotopic to the inclusion 
\begin{equation}
    \label{eq:inclusion}
    \Th(V^+) \to \Th(V^+\oplus \cH^+).
\end{equation}
\begin{Remark}
When $b_1(X)>0$, the usual family Bauer--Furuta invariant is defined over the Jacobian bundle $T^{b_1(X)}\cong H^1(X;\R)/H^1(X;\Z)\to J\to B$ (see \cite{baraglia2022bauer}*{Example 2.4, Remark 2.11}). For our purposes, it suffices to restrict the entire monopole map to the zero section of $J\to B$, which gives us the map (\ref{eq:finite dimensional monopole map}) (see \cite{baraglia2021constraints}*{Section 7}). 
\end{Remark}

\subsection{Cohomological constraint}
In this part, we will prove the following cohomological constraint, which is an analogue of Donaldson's diagonalization theorem:
\begin{Proposition}
    \label{prop:Euler class constraint}
    Let $X \to E \xrightarrow{p} B$ be a smooth family of spin $4$-manifolds with $\sigma(X)<0$, and suppose that $E$ admits an $\cL$-twisted family spin structure with $c_1(\cL) = a \in H^2(B;\Z)$.
    Then we have 
    \begin{equation}
        \label{eq:constraint}
        \sum_{i=0}^{b^+} w_i(\cH^+)q^{b^+-i} =0
    \end{equation}
    in $H_{\Pin(2)_{\cL}}^*(B;\F_2) = H^*(B;\F_2)[q,v]/(q^3+\bar aq)$.
    In particular, if $\cH^+$ is trivial over $B$, then $q^{b^+}=0$.
\end{Proposition}

To prove it, we first define the $\Pin(2)_{\cL}$-equivariant Euler class.
\begin{Definition}
    Let $V\to B$ be a real vector bundle equipped with a $\tilde G$-action. We define the \textbf{mod $2$ $\tilde G$-equivariant Euler class} by
    \begin{equation}
        e_{\tilde G}(V) \coloneqq w_{\rank V}(V_{h\tilde G}) \in H^*(B\tilde G;\F_2).
    \end{equation}
\end{Definition}

\begin{Lemma}
    \label{lem:calculation of Euler class}
    Let $p_W\colon W \to B$ be an $\HH_{\cL}$-bundle of rank $k$, and let $p_U\colon U \to B$ be an $\widetilde{\R}_{\cL}$-bundle of rank $l$, then 
    \begin{gather}
        \label{eq:quaternion Euler class}
        e_{\Pin(2)_{\cL}} (W) = v^k + \lambda_1 v^{k-1} + \cdots + \lambda_k,  \\
        \label{eq:real Euler class}
        e_{\Pin(2)_{\cL}} (U) = q^l + \mu_1 q^{l-1} + \cdots + \mu_l,
    \end{gather}
    where $\lambda_i \in H^{4i}(B;\F_2)$, and $\mu_j = w_j(U) \in H^{j}(B;\F_2)$.
\end{Lemma}
\begin{proof}
    Notice that the $\Pin(2)_{\cL}$-action on $W$ is the restriction of the $\mathrm{SU}(2)_{\cL}$-action. Therefore, we have 
    \begin{equation}
        \pi^* e_{\mathrm{SU}(2)_{\cL}}(W) = e_{\Pin(2)_{\cL}}(W),
    \end{equation}
    where $\pi \colon B\Pin(2)_{\cL} \to B\mathrm{SU}(2)_{\cL}$ is the fibration in the proof of Proposition \ref{prop:cohomology of BPin2_L}.
    Since $e_{\mathrm{SU}(2)_{\cL}}(W) \in H^*(B\mathrm{SU}(2)_{\cL};\F_2) = H^*(B;\F_2)[v]$, it can be written as 
    \begin{equation}
        e_{\mathrm{SU}(2)_{\cL}} (W) = v^k + \lambda_1 v^{k-1} + \cdots + \lambda_k.
    \end{equation}
    Since $\lambda_iv^{k-i} \in H^{4k}(B\mathrm{SU}(2)_{\cL};\F_2)$, we have $\lambda_i \in H^{4i}(B;\F_2)$.
    Notice that $\pi^*\colon H^*(B\mathrm{SU}(2)_{\cL};\F_2) \to H^*(B\Pin(2)_{\cL};\F_2)$ is an injection (see the proof of Proposition  \ref{prop:cohomology of BPin2_L}), so the first equation \eqref{eq:quaternion Euler class} holds.

    Next we turn to the second equation. Let $\xi_\eta \coloneqq (\widetilde{\R}_{\cL})_{h \Pin(2)_{\cL}}$, then $\xi_\eta$ is exactly the tautological bundle over $\bP(\eta) \simeq B\Pin(2)_{\cL}$ in the proof of Proposition \ref{prop:cohomology of BPin2_L}. Let $p$ be the projection $B\Pin(2)_\cL\to B$.
    Since $U\to B$ is an $\widetilde{\mathbb{R}}_{\cL}$-bundle, the Borel construction provides that $U_{h\Pin(2)_{\cL}} = p^*U \otimes \xi_\eta$.
    By the splitting principle, we may assume that $p^*U = L_1 \oplus \cdots \oplus L_l$. Set $x_j \coloneqq w_1(L_j)$, then 
    \begin{equation}
        w_l(p^*U \otimes \xi_\eta) = \prod_{j=1}^l (x_j+q) = \sum_{j=0}^l w_j(U)q^{l-j}.
    \end{equation}
\end{proof}

\begin{Remark}
    The coefficients $\lambda_i$ in (\ref{eq:quaternion Euler class}) correspond to the mod $2$ reductions of the characteristic classes $d^\alpha_i(W)$ introduced in \cite{vcadek2010quaternionic}, where $\alpha=\mathrm{Im} \HH_\cL$. 
\end{Remark}

\begin{Lemma}
    \label{lem:monic restriction}
    Let $R$ be a commutative unital ring, and let $P_{\pm} \in R[v]$ be monic polynomials of degree $r_{\pm}$ satisfying
    \begin{equation}
        \alpha P_+ = eP_-
    \end{equation}
    for some $\alpha\in R[v] , e \in R$.
    If $r_+>r_-$, then $e=0$.
\end{Lemma}
\begin{proof}
    If $e \neq 0$, then $eP_-$ has degree $r_-$, so $\alpha \neq 0$.
    Comparing degrees, we have 
    \begin{equation*}
        \deg(\alpha P_+) = \deg \alpha + \deg P_+ >0 + \deg P_- = \deg(eP_-),
    \end{equation*}
    which leads to a contradiction.
\end{proof}

\begin{proof}[Proof of Proposition~\ref{prop:Euler class constraint}]
    This is in fact a $\Pin(2)_{\cL}$-equivariant generalization of the arguments in \cite[Section 3]{baraglia2021constraints}.
    
    Since \eqref{eq:monopole after compactification} is $\Pin(2)_{\cL}$-equivariant, this induces the following diagram 
    \begin{equation*}
        \xymatrix{
            (S_B^{W^+})_{h\Pin(2)_{\cL}} \ar[r]^{\SW^{\text{fd}}} \ar[d] & (S_B^{W^-})_{h\Pin(2)_{\cL}} \ar[d] \\
            B\Pin(2)_{\cL} \ar[r]^{\id} & B\Pin(2)_{\cL}.
        }  
    \end{equation*}
   Since the map $\SW^{\text{fd}}$ preserves the sections at infinity, it induces a map of Thom spaces, still denoted by $\SW^{\text{fd}}$. Denote the Thom classes of $(W^{\pm})_{h\Pin(2)_{\cL}}$ as $\tau_{W^{\pm}}$, then we have
    \begin{equation}
        \widetilde H^*(\Th((W^{\pm})_{h\Pin(2)_{\cL}});\F_2) \cong H^*(B\Pin(2)_{\cL};\F_2)\cdot \tau_{W^{\pm}}.
    \end{equation}
    Therefore there exists a unique homogeneous class $\alpha \in H^*(B\Pin(2)_{\cL};\F_2)$ such that $(\SW^{\text{fd}})^* \tau_{W^-} = \alpha \tau_{W^+}$.
    The inclusion of fixed points  \eqref{eq:inclusion} gives the following homotopy commutative diagram, where we write $\mathrm{Th}(F)$ for $\mathrm{Th}(F_{h\mathrm{Pin}(2)_{\cL}})$ for brevity.
    \begin{equation*}
        \xymatrix{
            \Th(V^+) \ar[r]^-{i} \ar[d]^{j_+} & \Th(V^+\oplus \cH^+) \ar[d]^{j_-} \\
            \Th(W^+) \ar[r]^{\SW^{\text{fd}}} & \Th(W^-)
        }
    \end{equation*}
    Since pullback along each of these inclusions multiplies the Thom class by the Euler class of the omitted summand,  we have 
    \begin{gather}
        j_+^* \tau_{W^+} = e_{\Pin(2)_{\cL}}(U^+) \tau_{V^+}, \\
        j_-^* \tau_{W^-} = e_{\Pin(2)_{\cL}}(U^-) \tau_{V^+\oplus \cH^+}, \\
        i^* \tau_{V^+ \oplus \cH^+} = e_{\Pin(2)_{\cL}} (\cH^+) \tau_{V^+}.
    \end{gather}
    Putting these together, we have 
    \begin{equation}
        \alpha e_{\Pin(2)_{\cL}}(U^+) = e_{\Pin(2)_{\cL}}(\cH^+) e_{\Pin(2)_{\cL}}(U^-).
    \end{equation}
    The Atiyah--Singer index theorem implies that
    \begin{equation}
        \rank_{\HH_{\cL}} U^+-\rank_{\HH_{\cL}}U^- = \dfrac 12 \ind_{\C}D^+_{\tilde A} = -\dfrac {1}{16} \sigma(X)>0.
    \end{equation}
    Let $R=H^*(B;\F_2)[q]/(q^3+\bar a q)$. By Lemma \ref{lem:calculation of Euler class}, $P_{\pm} := e_{\Pin(2)_{\cL}}(U^{\pm})\in R[v]$ are monic polynomials with $\deg(P_+)>\deg(P_-)$, and $e:=e_{\Pin(2)_{\cL}}(\cH^+)\in R$.    So we immediately obtain the result by Lemma \ref{lem:monic restriction}.
\end{proof}

%% file: TwistSpinc.tex
\section{Twisted Family Real Spin$^c$ Structure}
\label{sec: twist spinc}
\subsection{Twisted family real \spinc structure}
Now we turn to the non-spin case. Still let $X\to E \xrightarrow{p} B$ be a smooth family. 
In this section, we introduce the notion of a twisted family real \spinc structure, which means that a family may not admit a family \spinc structure, but there can be a family \spinc structure on the double cover with antilinear monodromy.

Given a real line bundle $\cK \to B$, denote
\begin{gather*}
    t = w_1(\cK) \in H^1(B;\F_2), \quad x = p^*t \in H^1(E;\F_2).
\end{gather*}
Let $P_{\cK} \to B$ be the frame bundle of $\cK \to B$, which is a double cover. 
For the family $E\to B$, $\widetilde E \coloneqq E \times_B P_{\cK}$ is a double cover of $E$ equipped with the standard projection $q \colon \widetilde E \to E$ and the deck transformation $\tau \colon \widetilde E \to \widetilde E$.

\begin{Definition}
    \label{def:twist family real spinc}
    A \textbf{$\cK$-twisted family real \spinc structure} on $E$ consists of a family \spinc structure $\widetilde{\fr{s}}$ on $q^*T^vE$ together with a family of antilinear maps $I_{\tilde{x}}^{\pm} \colon \widetilde{S}^{\pm}_{\tilde{x}} \to \widetilde{S}^{\pm}_{\tau (\tilde{x})}\ (\tilde{x}\in \widetilde{E})$ , satisfying 
    \begin{gather*}
        I^2 = \id, \qquad 
        I^-(\tilde{\rho}(v) \cdot \psi) = \tilde{\rho}(\tau_*v)\cdot (I^+\psi),
    \end{gather*}
    where $\tilde{\rho}$ is the Clifford multiplication on $\tilde{S}$.
\end{Definition}

The quotients $S^{\pm} \coloneqq \widetilde{S}^{\pm}/I^{\pm}$ are real vector bundles of rank $4$ on $E$. 
When considering the induced antilinear involution $I_{\det}$ on $\det (\widetilde{S}^+)$, the quotient $\cS \coloneqq \det (\widetilde{S}^+)/I_{\det}$ is a real vector bundle of rank $2$.
It is easy to see that $\det (\cS) \cong p^*\cK$.
We call $S^\pm$ the \textbf{real spinor bundles}, and $\cS$ the \textbf{real characteristic bundle}.

A similar notion has appeared in Nakamura's works \cite{Nak13,Nak15}, where he studied spin$^{c_-}$ structures associated with double covers of individual manifolds. In our setting, the double cover of the family is pulled back from the base. To explain this relation, we recall some basic definitions. 
\begin{Definition}
    The group $\Spin^{c_-}(n)$ is defined by $\Spin(n) \times_{\{\pm 1\}} \Pin(2)$. 
\end{Definition}
We have identifications:
    \[\Spin^{c_-}(n)/\Spin^c(n)=\{\pm 1\},\]
    \[\Spin^{c_-}(n)/\Spin(n)=\mathrm{O}(2),\] \[\Spin^{c_-}(n)/\mathrm{Pin}(2)=\mathrm{SO}(n).\]
    
\begin{Definition}
    Let $X$ be a smooth manifold, $V$ be a principal $\mathrm{SO}(n)$-bundle over $X$.
    A spin$^{c_-}$-structure on $V$ is a $\Spin^{c_-}(n)$-lift of the $\mathrm{SO}(n)$-principal bundle $V $. Any such lift $P\to X$ determines a principal $\mathrm{O}(2)$-bundle $W\coloneqq P/\Spin(n)\to X$ and a double cover 
    $$\widetilde{X}\coloneqq P/\Spin^c(n)=W/\mathrm{SO}(2)\to X$$
classified by $w_1(W)\in H^1(X;\mathbb{Z}/2)$. Moreover, $P\to\widetilde{X}$ defines a \spinc structure on the pullback of $V$ to $\widetilde{X}$.
\end{Definition}

\begin{Proposition}
    \label{prop:real family spin induces spin}
    A $\cK$-twisted family real \spinc structure induces a $\mathrm{spin}^{c_-}$ structure on $T^vE$ with characteristic bundle $\cS$ and associated double cover $q:\widetilde{E}\to E$. This $\mathrm{spin}^{c_-}$ structure determines a spin structure on $T^vE \oplus \cS \oplus \det(\cS)$. In particular, 
    \begin{equation}
        w_2(T^vE) + w_2(\cS) = w_1(\cS)^2= x^2.
    \end{equation}
\end{Proposition}
\begin{proof}
    The arguments in \cite{Nak13}*{Section 3} and \cite{Nak15}*{Section 2} apply verbatim with the tangent bundle replaced by an arbitrary oriented real vector bundle.
\end{proof}

\begin{Remark}
    In fact, Definition \ref{def:twist family real spinc} naturally extends the previous notions of real \spinc structures on $4$-manifolds \cite{Nak13,kato2022nonsmoothable,konno2024involutions}. Given an orientation-preserving involution on a $4$-manifold $X$ with a compatible real \spinc structure, the Borel construction yields a $\cK$-twisted family real \spinc structure on 
    \[X\to X\times_{\Z/2} S^N \to \mathbb{RP}^N,\]
    where $\cK$ is the tautological line bundle over $\mathbb{RP}^N$.
\end{Remark}

% To prove this, we recall several facts
% \begin{Lemma}
%     \label{lem:AT property of Hermitian vector bundles}
%     Let $S$ be a local Hermitian bundle of rank $2$, then 
%     \begin{enumerate}
%         \item $\Lambda^2_- S^* \cong \fr{su}(S)$;
%         \item $\Lambda^2_+ S^* \cong \R \omega_J \oplus \operatorname{Re}\Lambda^{2,0}S^*$,
%     \end{enumerate}
%     where $\omega_J(u,v) \coloneqq g(Ju,v)$ is the local K\"ahler form.
% \end{Lemma}
% \begin{Lemma}
%     \label{lem:AT property of real rank 4 bundles}
%     Let $E$ be a real vector bundle of rank $4$, then $w_2(E) = w_2(\Lambda^2_+E^*) = w_2(\Lambda^2_-E^*)$.
% \end{Lemma}

% \begin{proof}[Proof of Proposition \ref{prop:real family spin induces spin}]
%     Clifford multiplication gives an isomorphism 
%     $$\Lambda^2_+(T^vE)^* \xrightarrow{\cong} \fr{su}(S^+).$$
%     Note that the monodromy acts by complex conjugation, the real line bundle $\R\omega_J$ generated by the local K\"ahler form is exactly $p^*\cK$.
%     On the other hand, the isomorphism $\det S^+ \cong \cS$ provides that $\operatorname{Re}\Lambda^{2,0}S^* \cong \cS^* \cong \cS$.
%     Therefore, $\Lambda^2_+(S^+)^* \cong p^*\cK \oplus \cS$.
    
%     Thus we have
%     \begin{align*}
%         w_2(T^vE)& = w_2(\Lambda^2_+(S^+)^*) = w_2(\cS \oplus p^*\cK) \\
%         & = w_2(\cS)+ x w_1(\cS) = w_2(\cS)+x^2. 
%     \end{align*}
%     This also implies that $w_2(T^vE \oplus \cS \oplus p^*\cK)=0$, which gives rise to a spin structure on it. 
% \end{proof}

Let $\vartheta$ denote the action of $C_2$ on $\C$ by complex conjugation. We similarly define 
\begin{gather}
    \C_{\cK} = P_{\cK} \times_{C_2} \C \cong \underline{\R}_B \oplus \ii\cK, \\
    S^1_{\cK} = P_{\cK} \times_{C_2} S^1.
\end{gather}
Since $\vartheta$ preserves $C_2 \cong \{\pm1\} \subset S^1$, there is an induced trivial normal subgroup bundle $\underline{C_2}_B \subset S^1_{\cK}$.

\begin{Proposition}\label{prop:cohomology of BS^1_K}
    $H^*(BS^1_{\cK};\F_2) = H^*(B;\F_2)[u]$, where $\deg u =2$.
    % The inclusion $\underline{C_2}_B \subset S^1_{\cK}$ induces 
    % \begin{equation}
    %     H^*(BS^1_{\cK};\F_2) \to H^*(B\underline{C_2}_B;\F_2) \cong H^*(B;\F_2)[s]
    % \end{equation}
    % which sends $u$ to $s^2 + ts$.
\end{Proposition}
\begin{proof}
  The real line bundle $\cK \to B$ can be pulled back from the universal line bundle $\xi \to BC_2$ via a map $f \colon B \to BC_2$. 
    We also have the pullback diagram of $BS^1$-fiber bundles as follows:
    \begin{equation*}
        \xymatrix{
            BS^1_{\cK} \ar[r]\ar[d] & BS^1_{\xi} \ar[d] \\
            B \ar[r]^f & BC_2.
        }
    \end{equation*}
    Complex conjugation on $BS^1 \cong \CP^\infty$ sends a generator of $H^2(BS^1;\Z)$ to its negative, so the induced action on  $H^*(BS^1;\F_2) = \F_2[\hat u]$ is trivial.

    Consider the Leray--Serre spectral sequence of $BS^1 \to BS^1_{\cK} \xrightarrow{p} B$. Its $E_2$-page is given by 
    \begin{equation}
        E_2 = H^*(B;\F_2) \otimes H^*(BS^1;\F_2) = H^*(B;\F_2)[\hat u],
    \end{equation}
    where $\hat u \in E_2^{0,2}$.
    Since $p$ admits a section given by basepoints, the Leibniz rule implies that 
    \begin{equation}
        d_r(a\hat u^k) = d_r(a) \hat u^k + a d_r(\hat u^k) = 0,
    \end{equation}
    where $a \in E_2^{*,0} \cong H^*(B;\F_2)$. Therefore all differentials vanish, and
    $$H^*(BS^1_{\cK};\F_2) = H^*(B;\F_2)[u],$$
    where $u$ is the image of $\hat u$ surviving in the $E_\infty$-page.

\end{proof}

Similarly to Definition \ref{def:twisted H-bundle}, we have the following definition:
\begin{Definition}
    \label{def:twsited C-bundle}
    Let $\cK \to B$ be a real line bundle as above and $f\colon M \to B$ be a smooth map.
    A real vector bundle $Q \to M$ is said to be a \textbf{$\cK$-twisted $\C$-bundle} if it admits a module bundle structure over $f^* \C_{\cK}$.
\end{Definition}
%这个概念好像也没有用到

\begin{Lemma}
    Let $(\tilde{\fr{s}},I)$ be a $\cK$-twisted family real \spinc structure and let $S^\pm \to E$ be the real spinor bundles as above. Then the following holds.
     \begin{enumerate}
        \item $S^\pm \to E$ are $\cK$-twisted $\C$-bundles.
        \item $\forall k \geq 0$, $L_k^2(E/B;S^\pm)$ are $\C_{\cK}$-modules.
        \item  Given an $\mathrm{O}(2)$-connection $A$ on $\cS$, there is an induced $\C_{\cK}$-linear family Dirac operator $D_{\tilde A}^+ \colon L_{k+1}^2(E/B;S^+) \to L_k^2(E/B;S^-)$. 
    \end{enumerate}
\end{Lemma}
\begin{proof}
    The first two statements follow as in Lemma \ref{lem:quaternion structure on spinor bundle}. 
    To prove the third statement, we will construct such a \emph{real family Dirac operator} from an $\mathrm{O}(2)$-connection $A$ on $\cS$. 
    Let $\nabla^{\cK}$ denote the flat connection on $\cK$. 
    Then we can obtain a Riemannian connection $\nabla^{W} = \nabla^{LC} \oplus A \oplus p^*\nabla^{\cK}$ on $W\coloneqq T^vE \oplus \cS \oplus p^*\cK$, where $\nabla^{LC}$ is the Levi--Civita connection on $T^vE$.
    By Proposition \ref{prop:real family spin induces spin}, $W$ admits a spin structure, so there is a unique induced spin connection $\tilde A$.

    The pullback bundle $q^*\cS$ can be identified with the complex line bundle $\det \tilde S^+$, and $q^*A$ is a unitary connection on $q^*\cS$.
    Notice that the structure group of $q^*W$ can be reduced to $\mathrm{SO}(4)\times \mathrm{SO}(2)$, the structure group on the spin lifting can be reduced to $\Spinc(4) \cong \Spin(4) \times_{\{\pm1\}} \Spin(2) \subset \Spin(7)$, which means that $\tilde A$ induces \spinc connections $\widetilde \nabla^{\pm}$ on $\widetilde S^{\pm}$.

    In fact, the connections $\widetilde \nabla^{\pm}$ descend to $S^{\pm}$. It suffices to check that 
    \begin{equation}
        (I^{\pm})^{-1} (\tau^* \widetilde \nabla^{\pm}) I^{\pm} = \widetilde \nabla^{\pm},
    \end{equation}
    which is easy to check.
    The Clifford multiplications also descend to the real bundles. 
    Fix $x \in E$ and a lift $\tilde x \in \tilde E$. 
    For $v\in T_x^vE$ and a spinor $\psi = [\tilde x, \tilde \psi] \in S^+_x$, we define 
    \begin{equation}
        \label{eq:real Clifford multi}
        \rho(v)\cdot \psi \coloneqq [\tilde x, \tilde{\rho}(v)\cdot \tilde \psi].
    \end{equation}
    To check this is well-defined, we consider another lift $\tau \tilde x$ of $x$. Then the same spinor $\psi$ can be represented by $[\tau \tilde x,I^+\tilde{\psi}]$.
    Then it is easy to see that
    \begin{equation}
        [\tau \tilde x, \tilde{\rho}(\tau_*v)\cdot (I^+\tilde{\psi})] = [\tau \tilde{x}, I^- (\tilde{\rho}(v)\cdot \tilde{\psi})] = [\tilde{x}, \tilde{\rho}(v)\tilde{\psi}].
    \end{equation}
    Therefore we have the globally defined \emph{real Clifford multiplication} $\rho \colon T^vE \otimes S^+ \to S^-$.
    The family Dirac operator $D_{\tilde A}^{+}$ is then defined as $\rho \circ \nabla^{+}$.
\end{proof}

\subsection{Real family monopole maps}
We use the following notations:
\begin{gather*}
    \cU^+ \coloneqq L_{k+1}^2(E/B;S^+), \quad \cU^- \coloneqq L_k^2(E/B;S^-), \\
    \cV^+ \coloneqq L_{k+1}^2\Omega_0^1(E/B;\ii p^*\cK), \quad \cV^- \coloneqq L_k^2 \Omega^2_+(E/B;\ii p^*\cK) \oplus L_k^2\Omega_0^0(E/B;\ii p^*\cK), \\
    \cW^+ \coloneqq \cU^+ \oplus \cV^+, \quad \cW^- \coloneqq \cU^- \oplus \cV^-.
\end{gather*}
 
In order to define the twisted family monopole map, we define the \textbf{twisted Clifford multiplication}.
    Using the $\C_{\cK}$-module structure on $S^\pm$, we define
    \begin{equation}
        \rho_{\cK} \colon (T^vE\otimes \ii p^*\cK) \otimes S^+ \to S^-
    \end{equation}
    by $\rho_{\cK}(v\otimes k) \cdot \psi \coloneqq \rho(v) \cdot (k \cdot \psi)$.
    Since $\rho\colon \Lambda^2_+ T^vE \to \fr{su}(S^+)$ is an isomorphism, $\rho_{\cK} \colon \Lambda^2_+(T^vE)\otimes \ii p^*\cK \to \End_0(S^+)$ is also an isomorphism, where $\End_0$ denotes the space of self-adjoint traceless endomorphisms commuting with the $\C_{\cK}$-action.

Fix a reference $\mathrm{O}(2)$-connection $A$ on $\cS$. Then for any $a \in \Omega^1(E/B;\ii p^*\cK)$, $A+a$ is still an $\mathrm{O}(2)$-connection on $\cS$ via the isomorphism $\det \cS \cong p^*\cK$. Then we have the twisted family monopole map:
\begin{Definition}
    \label{def:family twist monopole map}
    Under the notation above, the \textbf{twisted family monopole map} is 
    \begin{align*}
        \SW_B \colon \cU^+ \oplus \cV^+ & \to \cU^- \oplus \cV^-, \\
        (\phi, a) & \mapsto (D_{\tilde A + a}^+ \phi, \dd^+a - \rho_{\cK}^{-1}(\phi\phi^*)_0, \dd^*a).
    \end{align*}
\end{Definition}

Similarly, the finite dimensional approximation still holds, and we have a pointed $S^1_{\cK}$-equivariant map 
\begin{equation}
    \SW^{\text{fd}}_{B,+} \colon S^{W^+}_B \to S^{W_-}_B.
\end{equation}
The fixed point map of $\SW^{\text{fd}}_{B,+}$ is $S^1_{\cK}$-equivariantly homotopic to the inclusion 
\begin{equation}
    \label{eq:twsited inclusion}
    S^{V^+}_B \to S^{V^+ \oplus (\cH^+ \otimes \cK)}_B.
\end{equation}

\begin{Proposition}
    \label{prop:twist Euler class constraint}
    Consider the twisted Euler class $c \coloneqq \tilde e(\cS) \in H^2(E;\Z_x)$.
    If the restriction of $c^2 \in H^4(E;\Z_x \otimes \Z_x) \cong H^4(E;\Z)$ to a fiber satisfies 
    \begin{equation}
        \langle c^2|_{X}, [X]\rangle - \sigma(X)>0, 
    \end{equation}
    then we have
    \begin{equation}
        w_{b^+}(\cH^+ \otimes \cK) = \sum_{i=0}^{b^+}w_i(\cH^+)t^{b^+-i} = 0.
    \end{equation}
\end{Proposition}
\begin{proof}
    This is also an $S^1_{\cK}$-equivariant generalization of \cite[Section 3]{baraglia2021constraints}.
    In this case, we have the following commutative diagram 
    \begin{equation*}
        \xymatrix{
            (S_B^{W^+})_{hS^1_{\cK}}\ar[r]^{\SW^{\text{fd}}} \ar[d] & (S_B^{W^-})_{hS^1_{\cK}} \ar[d] \\
            BS^1_{\cK} \ar[r]^{\id} & BS^1_{\cK}.
        }
    \end{equation*}
    Since the map $\SW^{\text{fd}}$ preserves the sections at infinity, it induces a map of Thom spaces, still denoted by $\SW^{\text{fd}}$. The Thom isomorphism gives $\widetilde H^*(\Th((W^{\pm})_{hS^1_{\cK}});\F_2) \cong H^*(BS^1_{\cK};\F_2) \cdot \tau_{W^{\pm}}$, where $\tau_{W^{\pm}}$ is the Thom class of $(W^{\pm})_{hS^1_{\cK}}$.
    Therefore there exists a unique homogeneous class $\alpha \in H^*(BS^1_{\cK};\F_2)$ such that $(\SW^{\text{fd}})^*\tau_{W^-} = \alpha \tau_{W^+}$.
    The inclusion of $S^1$-fixed points \eqref{eq:twsited inclusion} gives the following homotopy commutative diagram, where we write $\mathrm{Th}(F)$ for $\mathrm{Th}(F_{hS^1_{\cK}})$ for brevity.
    \begin{equation}
        \xymatrix{
            \Th(V^+) \ar[r]\ar[d] & \Th(V^+\oplus(\cH^+\otimes \cK)) \ar[d] \\
            \Th(W^+) \ar[r]^{\SW^{\text{fd}}} & \Th(W^-).
        }
    \end{equation}
    As in the proof of Proposition \ref{prop:Euler class constraint}, we have 
    \begin{equation}
        \alpha e_{S^1_{\cK}} (U^+) = e_{S^1_{\cK}}(\cH^+ \otimes \cK) e_{S^1_{\cK}}(U^-).
    \end{equation}
    The Atiyah--Singer index theorem tells us that 
    \begin{equation}
        \rank_{\C_{\cK}} U^+ - \rank_{\C_{\cK}} U^- = \ind_{\C}D^+_{\tilde A} = \dfrac{\langle c^2|_X,[X]\rangle - \sigma(X)}{8}>0.
    \end{equation}
    Applying Lemma \ref{lem:monic restriction} and Proposition \ref{prop:cohomology of BS^1_K} to $R= H^*(B;\F_2)$, $P_{\pm} = e_{S^1_{\cK}}(U^{\pm})$ and $e=e_{S^1_{\cK}}(\cH^+ \otimes \cK)$, we obtain that $e_{S^1_{\cK}}(\cH^+ \otimes \cK) = 0$.
    By the definition of the equivariant Euler class and the splitting principle, we have 
    \begin{equation}
        e_{S^1_{\cK}}(\cH^+ \otimes \cK) = w_{b^+}(\cH^+\otimes \cK) = \sum_{i=0}^{b^+} w_i(\cH^+) w_1(\cK)^{b^+-i} = \sum_{i=0}^{b^+}w_i(\cH^+)t^{b^+-i},
    \end{equation}
    which completes the proof.
\end{proof}

%% file: CircleAction.tex
\section{Extension of Circle Actions and Spin Families}
\label{sec: circle}
In this section, we use the Euler class constraint derived in Section \ref{sec: twist spin} to obstruct homotopy coherent extensions of circle actions. First, we prove Theorem \ref{Thm: nilpotency} as a simple corollary of Proposition \ref{prop:Euler class constraint}.
\begin{proof}[Proof of Theorem \ref{Thm: nilpotency}]
    By changing the orientation of $X$, we may assume $\sigma(X)<0$. Let $\pi: E\to B$ be a smooth $X$-bundle. By Lemma \ref{lem:existence of twist spin}, $E$ admits an $\mathcal{L}$-twisted family spin structure with $c_1(\mathcal{L})=a, w_2(T^vE)=\pi^*\bar{a}$. \par
    Since $B$ is simply-connected, the flat bundle $H^2(E/B;\mathbb{R})$ is trivial with constant fiberwise intersection form. So the subbundle $\mathcal{H}^+$ is also trivial. By Proposition \ref{prop:Euler class constraint}, we have $q^{b^+}=0$ in $H^*(B;\mathbb{F}_2)[q]/(q^3+\bar{a}q)$. On the other hand, we have \[q^{2s+1}=\bar{a}^{s}q\ (s\geq 0),\quad q^{2s}=\bar{a}^{s-1}q^2\ (s\geq 1).\]
Thus, $\bar{a}^{\lfloor(b^+-1)/2\rfloor}=0$.      
\end{proof}

Theorem \ref{thm: spin over CP infty} is a special case of Theorem \ref{Thm: nilpotency}.
\begin{proof}[Proof of Theorem \ref{thm: spin over CP infty}]
    Let $B=\mathbb{CP}^N$, which satisfies the conditions of Theorem \ref{Thm: nilpotency}. So for any smooth $X$-bundle $\pi:E\to B$, there exists $a\in H^2(B;\mathbb{Z})$ such that $w_2(T^vE)=\pi^*\bar{a}$ and $\bar{a}^{\lfloor(b^+(X)-1)/2\rfloor}=0$. Thus for $N \geq {\lfloor(b^+(X)-1)/2\rfloor}$, $\bar{a}=0$ by the cohomology ring structure of $B$. So $T^vE$ is spin.
\end{proof}

Finally, Theorem \ref{thm: circle action} is a straightforward corollary of Theorem \ref{thm: spin over CP infty}.
\begin{proof}[Proof of Theorem \ref{thm: circle action}]
    Suppose for contradiction that the boundary $S^1$-action extends homotopy coherently to the whole $X^\circ=X-D^4$. Then for any $N$, there exists a smooth $X^\circ$-bundle $\pi^\circ: E^\circ_N\to \mathbb{CP}^N$ with an isomorphism $\partial E_N^\circ\cong S^{2N+1}\times_{S^1}S^3$. Here $S^1$ acts on $S^{2N+1}$ by complex scalar multiplication and acts on $S^3$ by the weighted multiplication $(z,w)\mapsto(e^{\mathrm{i}m\theta}z, e^{\mathrm{i}n\theta}w)$ with $m+n$ odd.  Note that this weighted multiplication extends linearly to $D^4$. Let $L\to \mathbb{CP}^N$ be the complex line bundle with $\langle c_1(L),[\mathbb{CP}^1]\rangle =1$. Let $V=L^{\otimes m}\oplus L^{\otimes n}$. Then we can glue $E^\circ_N$ with the disk bundle $D(V)$ using the isomorphism of the boundary bundles to get a smooth $X$-bundle $\pi: E_N\to \mathbb{CP}^N$. The zero section of $D(V)$ becomes a section $s$ of $\pi$ and $s^*T^vE_N\cong V_\mathbb{R}$. So
    $$s^*w_2(T^vE_N)=w_2(V_\mathbb{R})=(m+n)w_2(L_\mathbb{R})\neq 0.$$ 
    This contradicts Theorem \ref{thm: spin over CP infty} for sufficiently large $N$.
\end{proof}

%% file: Nielsen.tex
\section{Homotopy Coherent Nielsen Realizations}
\label{sec:Nielsen}
Using the constraints developed in Sections \ref{sec: twist spin} and \ref{sec: twist spinc}, we prove that Dehn twists along $(\pm 2)$-spheres and reflections along $(-1)$-spheres are not homotopy coherently Nielsen realizable in certain spin $4$-manifolds and their blow-ups. 

Throughout this section, we will denote $\tau_S$ to be the Dehn twist along a $(\pm2)$-sphere $S$ in $X$ and $r_S$ to be the reflection along a $(-1)$-sphere $S$ in $X$. For explicit definitions, see \cite[Sections 4 and 5]{lin2026homotopy}.

\subsection{Dehn twists along $(\pm 2)$-spheres}
\label{subsec: Dehn}
\begin{Proposition}\label{Prop: spin vertical tangent bundle}
    Let $B$ be a connected, smooth manifold with $\pi_1(B)\cong\mathbb{Z}/2, \pi_2(B)=0$. Let $X$ be a closed, connected, oriented smooth $4$-manifold. Let $\pi: E\to B$ be a smooth $X$-bundle. The nontrivial monodromy of $\pi$ induces an automorphism $r: H^2(X;\mathbb{Z})\to H^2(X;\mathbb{Z})$. If $T^v E$ is spin, then for any $x\in H^2(X;\mathbb{Z})$, $x\cdot r(x)$ is even.
\end{Proposition}
\begin{proof}
    Let $p:\widetilde{B}\to B$ be the universal double cover of $B$. Since $\pi_2(B)=0$, we have $H^2(\widetilde{B};\mathbb{Z})=0$. Let $t$ be the generator of $H^1(B;\mathbb{Z}/2)\cong \mathbb{Z}/2$. Adding cells of dimension greater than $3$ does not change $H^2(B;\mathbb{Z}/2)$, so
    \[H^2(B;\mathbb{Z}/2)\cong H^2(\mathbb{RP}^\infty;\mathbb{Z}/2)\]
    is generated by $t^2$. Consider the pullback diagram:
    \begin{center}
        \begin{tikzcd}
\widetilde{E} \arrow[d, "\widetilde{\pi}"'] \arrow[r, "\widetilde{p}"] & E \arrow[d, "\pi"] \\
\widetilde{B} \arrow[r, "p"]                           & B                 
\end{tikzcd}
    \end{center}
    Let $g$ be the deck transformation of the double cover $\widetilde{p}:\widetilde{E}\to E$ and $\widetilde{i}:X\to \widetilde{E}$ be the inclusion of the fiber. \par
    \textbf{Claim:} $\widetilde{i}^*:H^2(\widetilde{E};\mathbb{Z})\to H^2(X;\mathbb{Z})$ is surjective. \\
    To prove the claim, it suffices to show the following differential in the $E_3$-page of Leray--Serre spectral sequence for $\widetilde{\pi}$ vanishes:
    \[d_3: H^2(X;\mathbb{Z})\to H^3(\widetilde{B};\mathbb{Z}).\]
    We first work with rational coefficients. For any $x\in H^2(X;\mathbb{Q})$, take the largest $k$ such that $x^k\neq 0$. Then 
    \[0=d_3(x^{k+1})=(k+1)d_3(x)\otimes x^k.\]
So $d_3(x)=0$. Since $H_2(\widetilde{B};\mathbb{Z})=0$, the homomorphism $H^3(\widetilde{B};\mathbb{Z})\to H^3(\widetilde{B};\mathbb{Q})$ is injective. By naturality with respect to change of coefficients, $d_3$ also vanishes on $E_3^{0,2}$ with integral coefficients. Thus the claim holds: for any $x\in H^2(X;\mathbb{Z})$, there exists an extension $\eta\in H^2(\widetilde{E};\mathbb{Z})$.\par
    For a finite covering $c: \widetilde{A}\to A$ and a vector bundle $F\to \widetilde{A}$, the additive transfer (also known as direct image) \(c_*F\to A\) is obtained by taking direct sums over the fibers of \(c\), while the multiplicative transfer \(\mathrm{N}_c(F)\to A\) is obtained by taking tensor products over those fibers. 
    The transfer map $\mathrm{Tr}_c\colon H^k(\widetilde{A};\Z) \to H^k(A;\Z)$ could be induced by the map on the chain level defined as 
    \begin{align*}
        \mathrm{Tr}_c \colon C^k(\widetilde{A};\Z) & \to C^k(A;\Z) \\
        u  & \mapsto \bigg(\sigma \mapsto \sum_{c(\widetilde{\sigma})=\sigma} u(\widetilde{\sigma})\bigg),
    \end{align*}
    where $\sigma\colon \Delta^k \to A$  and $\widetilde{\sigma}\colon \Delta^k \to \widetilde{A}$ are $k$-simplices.
    
    Take the complex line bundle $M\to\widetilde{E}$ with $c_1(M)=\eta$. Let $W=\widetilde{p}_*M$ be a complex vector bundle of rank $2$ over $E$. Then 
    \begin{equation*}
        \widetilde{p}^*W\cong M\oplus g^*M,\quad c_2(W)\big|_X=x\smile r(x), \quad \pi_!c_2(W)=x\cdot r(x),
    \end{equation*}
    where $\pi_! \colon H^*(\widetilde{E};\F_2) \to H^{*-4}(\widetilde{B};\F_2)$ is the Gysin map. For convenience, denote $m:=x\cdot r(x)$. Take the real line bundle $L\to B$ with $w_1(L)=t$. Let $\Lambda=L\otimes_\mathbb{R}\mathbb{C}$, $\lambda=c_1(\Lambda)$ with mod $2$ reduction $\bar{\lambda}=t^2$. Then we have
    \[\mathrm{det}(W)=\mathrm{det}(\widetilde{p}_*M)\cong \mathrm{N}_{\widetilde{p}}(M)\otimes\pi^*\Lambda.\]
Hence $c_1(W)=\mathrm{Tr}_{\widetilde{p}}(\eta)+\pi^*\lambda$. Then 
\begin{align*}
    \pi_!(c_1(W)c_2(W))&=\pi_!((\mathrm{Tr}_{\widetilde{p}}\eta)c_2(W))+\pi_!((\pi^*\lambda)c_2(W))\\
    &=\mathrm{Tr}_p\widetilde{\pi}_!(\eta \widetilde{p}^*c_2(W))+\lambda\pi_! c_2(W)\\
    &=m\lambda.
\end{align*}
Here the second equality follows from the compatibility of pushforward and transfer, and the third equality holds because $\widetilde{\pi}_!(\eta \widetilde{p}^*c_2(W))\in H^2(\widetilde{B};\mathbb{Z})=0$. Finally we get:
\begin{align*}
    0&=\mathrm{Sq}^2(\bar{m})=\mathrm{Sq}^2(\pi_!w_4(W))\\
    &=\pi_!(\mathrm{Sq}^2w_4(W))+\pi_!(w_2(T^vE)w_4(W))\\
    &=\pi_!(w_2(W)w_4(W))+\pi_!(w_2(T^vE)w_4(W))\\
    &=\bar{m}t^2+\pi_!(w_2(T^vE)w_4(W)).
\end{align*}
The third equality follows from the Gysin--Steenrod formula:
\[\mathrm{Sq}(\pi_!a)=\pi_!(w(-T^vE)\smile\mathrm{Sq}(a))\]
for any $a\in H^*(E;\mathbb{Z}/2)$. The fourth equality follows from Wu's formula for the Steenrod square of Stiefel--Whitney classes.  Therefore, if $T^vE$ is spin, i.e. $w_2(T^vE)=0$, then $\bar{m}t^2=0$. Since $t^2\neq 0$, $m$ must be even.
\end{proof}

\begin{Corollary}\label{Cor: Dehn twist nonspin}
    Let $X$ be a closed, connected, oriented, smooth, spin 4-manifold. Let $S$ be a smoothly embedded 2-sphere in $X$ with self-intersection number $\pm 2$. Let $B=\mathbb{RP}^N$ with $N\geq 3$. Let $\pi: E\to B$ be a smooth $X$-bundle with monodromy $[\tau_S]$. Then $w_2(T^vE)=\pi^* t^2\neq 0$, where $t \in H^1(\RP^N;\F_2)$ is the generator.
\end{Corollary}
\begin{proof}
     Let $\delta=\mathrm{PD}[S]$, $\delta^2=\pm 2$. Pick $x\in H^2(X;\mathbb{Z})$ such that $x\cdot\delta=1$. Let $\tau_S$ be the Dehn twist along $S$. Then $x\cdot\tau_S^*x$ is odd. So by Proposition \ref{Prop: spin vertical tangent bundle} $w_2(T^vE)\neq 0$. Since $X$ is spin and the monodromy $\tau_S$ preserves every spin structure on $X$, by Lemma \ref{lem:existence of twist spin} we have $w_2(T^vE)=\pi^* t^2$.
\end{proof}

\begin{proof}[Proof of Theorem \ref{Thm: Dehn twist}]
    By changing the orientation if needed, we may assume $\sigma(X)<0$.  Let $S$ be a smoothly embedded sphere in $X$ with self-intersection $\pm 2$. Suppose there exists a smooth $X$-bundle 
    \[\pi: E\to \mathbb{RP}^N\]
    with $N\geq \max \{b^+(X)-1, 3\}$ and monodromy $[\tau_S]$.
    Then by Corollary \ref{Cor: Dehn twist nonspin}, $w_2(T^vE)=\pi^*t^2\neq 0$. Let $\ell $ be the real line bundle over $\mathbb{RP}^N$ with $w_1(\ell)=t$. Let $\mathcal{L}=\ell\otimes\mathbb{C}$ be the complexification of $l$, then $w_2(\mathcal{L})=t^2$. By Lemma \ref{lem:existence of twist spin}, there exists an $\mathcal{L}$-twisted family spin structure on $E$. By Proposition \ref{prop:Euler class constraint}, \eqref{eq:constraint} holds in $R_N=\mathbb{F}_2[t, q]/(t^{N+1}, q^3+t^2q)$. Note that in $R_N$ we have:
\[q^{2s+1}=t^{2s}q\ (s\geq 0),\quad q^{2s}=t^{2s-2}q^2\ (s\geq 1).\]
\textbf{Case 1:} $[S]^2=-2$. Then $\mathcal{H}^+$ is trivial. So $q^{b^+(X)}=0$. But 
\[q^{b^+}=\begin{cases}
    t^{b^+-1}q, &b^+ \text{ odd } \\
    t^{b^+-2}q^2, &b^+ \text{ even }
\end{cases}\]
Since $N\geq b^+-1$, $t^{b^+-1}\neq 0$. Contradiction!\\
\textbf{Case 2:} $[S]^2=2$. Then $\mathcal{H}^+\cong \mathbb{R}^{b^+-1}\oplus \ell$. By \eqref{eq:constraint}, $q^{b^+}+tq^{b^+-1}=0$. On the other hand, $q^{b^+}+tq^{b^+-1}=t^{b^+-2}q^2+t^{b^+-1}q$ in $R_N$.  But $t^{b^+-1}\neq 0$ and $q, q^2$ are independent. Contradiction! 
 \end{proof}

 \subsection{Reflections along $(-1)$-spheres}
\label{subsec: reflection}
The following proposition gives a sufficient condition for the existence of a twisted family real \spinc structure.
\begin{Proposition}\label{prop:existence of twisted family real spinc}
    Let $X$ be a closed connected oriented smooth $4$-manifold, $B$ be a connected smooth manifold with $\pi_1(B)\cong \mathbb{Z}/2$, $\pi_2(B)=0$, and $\pi: E\to B$ be a smooth $X$-bundle. Let $r\in\pi_0(\Diff(X))$ be the nontrivial monodromy of $E$, and $\mathcal{K}\to B$ be the nontrivial real line bundle over $B$. Suppose that:
    \begin{enumerate}[label=\textup{(\roman*)},ref=(\roman*)]
        \item \label{cond:trivial action}  $r^*$ acts trivially on $H^1(X;\mathbb{Z})$.
        \item \label{cond:real structure} There exists a \spinc structure $\mathfrak{s}$ on $X$ such that $r^*\mathfrak{s}\cong \bar{\mathfrak{s}}$.
        \item \label{cond:odd intersection} There exists $a\in H^2(X;\mathbb{Z})$ such that $a\cdot r^*(a)$ is odd.
    \end{enumerate}
Then there exists a $\mathcal{K}$-twisted family real \spinc structure on $E$ such that its restriction to each fiber is isomorphic to $\mathfrak{s}$.
\end{Proposition}

\begin{proof}
   Let $\widetilde{B}$ be the double cover of $B$ and let $\widetilde{E}\to \widetilde{B}$ be the pullback bundle with deck transformation $\tau:\widetilde{E}\to\widetilde{E}$. Since $\pi_i(\widetilde{B})=0$ for $i=1,2$, we have $H^1(\widetilde{B};R)=H^2(\widetilde{B};R)=0$ for any coefficient ring $R$ and $H^3(\widetilde{B};\mathbb{Z})$ is torsion free. \par
    \textbf{Step 1.} Extend $\mathfrak{s}$ to a family \spinc structure on $\widetilde{E}$. \par
    Consider the Leray--Serre spectral sequence of $X\to \widetilde{E}\to\widetilde{B}$ with $\mathbb{Z}$-coefficients. Note that by condition \ref{cond:odd intersection}, there exists some $u\in H^2(X;\mathbb{Z})$ such that $u^2\neq 0$: if $a^2=0$, then $(a+r^*(a))^2=2 a\cdot r^*(a)\neq 0$. Since $0=d_3(u^3)=3u^2 d_3(u)$ and $u^2\neq 0$, we have $d_3(u)=0$. Then for any $v\in H^2(X;\mathbb{Z})$, we have $0=d_3(u^2v)=u^2d_3(v)$, so $d_3(v)=0$. Therefore, we have isomorphisms induced by the restriction map:
    \[H^k(\widetilde{E};\mathbb{Z})\cong H^k(X;\mathbb{Z}), \ k=1,2.\]
So there exists a unique class $c\in H^2(\widetilde{E};\mathbb{Z})$ such that $c|_X=c_1(\mathfrak{s})$. 
On the other hand, the Leray--Serre spectral sequence of $X\to \widetilde{E}\to\widetilde{B}$ with $\mathbb{Z}/2$-coefficients gives an injection:
\[H^2(\widetilde{E};\mathbb{Z}/2)\hookrightarrow H^2(X;\mathbb{Z}/2).\]
So we have $c\equiv w_2(T^v\widetilde{E})\mod 2$. Hence $T^v\widetilde{E}$ admits a \spinc structure $\widetilde{\fr{s}}$ extending $\mathfrak{s}$. Since the sets of \spinc structures on $T^v\widetilde{E}$ and $TX$ are affine spaces over $H^2(\widetilde{E};\mathbb{Z})$ and $H^2(X;\mathbb{Z})$, respectively, the extension is unique. 
\par
\textbf{Step 2.} Normalize the antilinear lift of $\tau$.\par
By the uniqueness of extension and condition \ref{cond:real structure}, we have:
\[\tau^*\widetilde{\mathfrak{s}}\cong \bar{\widetilde{\mathfrak{s}}}.\]
So there exists an antilinear lift of $\tau$ to the spinor bundles $I:\widetilde{S}^\pm\to \widetilde{S}^\pm$ which is compatible with the Clifford multiplications. Its square is a gauge transformation
\[I^2=\varphi:\widetilde{E}\to S^1\]
with $\tau^*\varphi=\varphi^{-1}$. Combined with condition \ref{cond:trivial action}, we have
\[[\varphi]=\tau^*[\varphi]=-[\varphi].\]
So $[\varphi]=0$ because $H^1(\widetilde{E};\mathbb{Z})$ is torsion-free. Hence $\varphi=e^{\mathrm{i}f}$ for some function $f:\widetilde{E}\to\mathbb{R}$. By replacing $I$ with $e^{\mathrm{i}f/2}I$, we may assume $I^2=\pm 1$. \par
\textbf{Step 3.} Prove that $I^2=1$.\par
Denote $t=w_1(\mathcal{K})$ and $x=\pi^*t$. Suppose for contradiction that $I^2=-1$. Then this gives a $\mathrm{spin}^{c_+}$ structure on $T^v E$, so there exists a real vector bundle $S\to E$ of rank $2$ such that $w_1(S)=x, w_2(S)=w_2(T^vE)$ (see \cite{Nak13}*{Remark 3.8}). By Step 1, there exists a complex line bundle $L\to \widetilde{E}$ such that $c_1(L)|_X=a$. Let $p:\widetilde{E}\to E$ be the double cover. Let $F=p_*L$ be the direct image. Then $p^*F=L\oplus\tau^*L$. Let $u=c_2(F)$, then $\pi_! u=a\cdot r^*(a)$ is odd. \par
Consider the homotopy fibration
\[\widetilde{B}\to E\mathbb{Z}/2\times_{\mathbb{Z}/2}\widetilde{B}\simeq B\to B\mathbb{Z}/2.\]
Since $\widetilde{B}$ is $2$-connected, by the Leray--Serre spectral sequence we have 
\[H^2(B;\mathbb{Z}_t)\cong H^2(B\mathbb{Z}/2;\mathbb{Z}_{\mathrm{sgn}})=0.\]
Thus, $\pi_!(\widetilde{e}(S)u)\in H^2(B;\mathbb{Z}_t)=0$, whose mod $2$ reduction gives $\pi_!(w_2(T^vE)\bar{u})=0$. In fact, this argument proves that $\pi_!(w_2(D)\bar{u})=0$ for any rank $2$ real vector bundle $D\to E$ with $w_1(D)=x$.\par
For the rank $3$ real vector bundle $\mathfrak{su}(F)$, we have $w_2(\mathfrak{su}(F))=\overline{c_1(F)}$. The decomposition of $\mathfrak{su}(2)$ into diagonal and off-diagonal matrices yields a splitting 
\[\mathfrak{su}(F)\cong \pi^*\mathcal{K}\oplus T\]with $w_1(T)=x$. So we have
\[\pi_!(\mathrm{Sq}^2\bar{u})=\pi_!(\overline{c_1(F})\bar{u})=\pi_!((w_2(T)+x^2)\bar{u})=t^2.\]
Then 
\[0=\mathrm{Sq}^2(\pi_!\bar{u})=\pi_!(\mathrm{Sq}^2(\bar{u})+w_2(T^vE)\bar{u})=t^2.\]
But $t^2$ is the generator of $H^2(B;\mathbb{Z}/2)$, so we get a contradiction. Therefore, $I^2=1$ and $(\widetilde{s},I)$ is the desired $\mathcal{K}$-twisted family real \spinc structure on $E$.
\end{proof}

\begin{Corollary}
    Let $X$ be a closed smooth spin 4-manifold, $r_S$ be the simultaneous reflection along all the $n$ exceptional $(-1)$-spheres $S \coloneqq S_1\sqcup \cdots \sqcup S_n$ in $X'=X\# n\overline{\mathbb{CP}^2}$, $B=\mathbb{RP}^N$ with $N\geq 3$, and $\pi: E\to B$ be a smooth $X'$-bundle with monodromy $[r_S]$. Fix any spin \spinc structure $\mathfrak{s}_0$ on $X$,  and let $\mathfrak{s}_i$ be the \spinc structure on the $i$-th $\overline{\mathbb{CP}^2}$ with $c_1(\mathfrak{s}_i)=e_i:=\mathrm{PD}(S_i)$. Set $\mathfrak{s}=\mathfrak{s}_0\#\mathfrak{s}_1\#\cdots\#\mathfrak{s}_n$. Then there exists a $\mathcal{K}$-twisted family real \spinc structure on $E$ extending $\mathfrak{s}$, where $\mathcal{K}$ is the nontrivial real line bundle over $B$.
\end{Corollary}
\begin{proof}
    The conditions \ref{cond:trivial action} and \ref{cond:real structure} are immediately satisfied. For condition \ref{cond:odd intersection}, take $a=e_1$, then $a\cdot r_S(a)=-e_1^2=1$ is odd. 
\end{proof}

Now we can use the Euler class constraint obtained in Section \ref{sec: twist spinc} to prove that reflections are not homotopy coherently realizable.
\begin{proof}[Proof of Theorem \ref{Thm: Reflection}]
    Let $c=\widetilde{e}(\mathcal{S})$. Note that $c|_{X'}=c_1(\mathfrak{s})=e_1+\cdots+e_n$. So $\langle c^2|_{X'},[X']\rangle -\sigma(X')=-\sigma(X)>0$. Hence, by Proposition \ref{prop:twist Euler class constraint}, we have 
    \[\sum_{i=0}^{b^+}w_i(\cH^+)t^{b^+-i} = 0.\]
    Since the monodromy of $\mathcal{H^+}$ induced by $r_S$ is trivial, we have $t^{b^+}=0$. Contradiction! 
\end{proof}
\begin{Remark}
Both the assumption $\sigma(X)<0$ and the requirement of \textbf{simultaneous} reflections are essential for Theorem \ref{Thm: Reflection} to hold. In fact, for $n=2$, $X=S^2\times S^2$ or $\overline{K3}\#m(S^2\times S^2)$ with $m\gg 0$, $r_S$ is smoothly isotopic to an involution. These counterexamples can be constructed using a circle action and Bertini involutions respectively (cf. \cite{Lee23}*{Sections 3 and 4}). Moreover, for $X=K3\#(S^2\times S^2)$ and $n=2$, reflection along one exceptional divisor can be realized as a smooth involution, while the simultaneous reflection is not homotopy coherently Nielsen realizable (cf. \cite{MM80}*{Theorem 5.3}). 
\end{Remark}